\documentclass[11pt,a4paper]{amsart}

\usepackage{amssymb,amsmath,amsthm}
\usepackage{color}
\definecolor{EgyptianBlue}{rgb}{0.06, 0.2, 0.65}

\usepackage[backend=biber,style=numeric,sorting=nyt,
            giveninits=true,maxbibnames=99]{biblatex}
\DeclareFieldFormat[article]{volume}{\mkbibbold{#1}}
\DeclareFieldFormat[article]{number}{\bibstring{number}\addnbspace#1}
\DeclareFieldFormat[article]{pages}{#1}
\DeclareFieldFormat[article,inproceedings,unpublished]{title}{#1}
\renewbibmacro*{journal+issuetitle}{%
  \usebibmacro{journal}%
  \newunit\printfield{series}%
  \setunit{\addspace}\printfield{volume}%
  \setunit{\addspace}\usebibmacro{issue+date}%
  \setunit{\addcomma\space}\printfield{number}%
  \setunit{\bibeidpunct}\printfield{eid}%
  \setunit{\addcolon\space}\usebibmacro{issue}%
  \newunit}
\AtEveryBibitem{%
  \ifentrytype{article}{\renewbibmacro*{in:}{}}{}} 
\AtEveryBibitem{%
  \ifentrytype{book}
    {\clearfield{pages}\clearfield{pagetotal}}
    {}}
\usepackage{libertine}

\usepackage[width=154mm,height=245mm,centering,headsep=6mm]{geometry}
\usepackage{microtype}
\usepackage[colorlinks,allcolors=EgyptianBlue]{hyperref}
\AtBeginBibliography{\setlength{\emergencystretch}{2em}}
\newcommand*{\formatarxivpreprint}{%
  \ifentrytype{unpublished}
    {\iffieldequalstr{eprinttype}{arxiv}
       {\renewbibmacro*{location+date}{%
          \printtext{\mbox{\usebibmacro{eprint}}}%
          \clearfield{eprint}%
          \setunit{\addspace}%
          \printtext[parens]{\printdate}}}
       {}}
    {}}
\AtEveryBibitem{\formatarxivpreprint}

\DeclareFieldFormat[online]{urldate}{%
  \mkbibparens{accessed\space#1}}

\DeclareFieldFormat[online]{url}{%
  \iffieldundef{entrysubtype}
    {\url{#1}}
    {\href{#1}{\thefield{entrysubtype}}}}
\hypersetup{pdftitle={Preprints and online manuscripts},pdfauthor={}}

\usepackage{bbold}
\DeclareMathAlphabet{\mathbbold}{U}{bbold}{m}{n}
\def\k{\mathbbold{k}}%

\theoremstyle{plain}
\newtheorem{theorem}{Theorem}[section]
\newtheorem{corollary}[theorem]{Corollary}
\newtheorem{lemma}[theorem]{Lemma}
\newtheorem{proposition}[theorem]{Proposition}
\theoremstyle{definition}
\newtheorem{definition}[theorem]{Definition}
\newtheorem{remark}[theorem]{Remark}

\DeclareMathAlphabet{\pazocal}{OMS}{zplm}{m}{n}
\def\calH{\pazocal{H}}
\newcommand{\Iint}{I_{\mathrm{int}}}
\newcommand{\Sint}{S_{\mathrm{int}}}
\newcommand{\sS}{\mathfrak S}
\newcommand{\frg}{\mathfrak g}
\newcommand{\cyc}{\mathrm{cyc}}
\DeclareMathOperator{\ad}{ad}
\DeclareMathOperator{\gr}{gr}
\DeclareMathOperator{\Proj}{Proj}
\DeclareMathOperator{\Alt}{Alt}
\DeclareMathOperator{\Res}{Res}
\newcommand{\stw}{\mathrm{st}_3}
\newcommand{\stLie}{\mathrm{st}^{\mathrm{Lie}}_5}
\hypersetup{pdftitle={Lie and weak identities of polynomial vector fields on the line},
  pdfauthor={Vladimir Dotsenko, Alexey Petukhov, Hongjie Wang, Baoyu Zhang}}
\begin{document}
\title[Lie and weak identities of vector fields on the line]
  {Lie and weak identities of polynomial vector fields on the line}
\author
{Vladimir Dotsenko}
\address[V. Dotsenko]{Institute of Mathematics, Academy of Mathematics and Systems Science,
Chinese Academy of Sciences, Beijing 100190, China}
\address[V. Dotsenko]{Institut de Recherche Math\'ematique Avanc\'ee, UMR 7501,
Universit\'e de Strasbourg et CNRS, 7 rue Ren\'e-Descartes, 67000 Strasbourg, France}
\email{\href{mailto:vdotsenko@unistra.fr}{vdotsenko@unistra.fr}}

\author
{Alexey Petukhov}
\address[A. Petukhov]{Institute for Information Transmission Problems (Kharkevich Institute),
Russian Academy of Sciences, Bolshoy Karetniy 19--1, 127994 Moscow, Russia}
\email{\href{mailto:alex--2@yandex.ru}{alex-{}-2@yandex.ru}}

\author
{Hongjie Wang}
\address[H. Wang]{Chern Institute of Mathematics \& LPMC,
Nankai University, Tianjin 300071, China}
\email{\href{mailto:hongjiewang@mail.nankai.edu.cn}{hongjiewang@mail.nankai.edu.cn}}

\author
{Baoyu Zhang}
\address[B. Zhang]{School of Mathematics, University of Birmingham,
Birmingham B15 2TT, UK}
\email{\href{mailto:baoyuzhang.math@outlook.com}{baoyuzhang.math@outlook.com}}

\begin{abstract}
We prove that, in characteristic zero, all Lie identities of the
Lie algebra $W_1$ of polynomial vector fields on the line follow
from the standard identity of degree five, settling a conjecture
of Kirillov, Ovsienko and Udalova and of Razmyslov. We also prove
that all weak identities of $W_1$ in the first Weyl algebra $A_1$
follow from the associative standard identity of degree three.
Our proofs use the \emph{integrability algebra} of the free Lie
algebra $L(X)$, a quadratic quotient of its symmetric algebra.
The projective spectrum of this quotient parametrises the
subalgebras of codimension one in $L(X)$. The intersection of all such subalgebras is precisely the
ideal of Lie identities of $W_1$, which is also the nilradical of the integrability algebra.
The intersection of the
right ideals of $U(L(X))$ generated by these subalgebras is precisely the
ideal of weak identities of $(A_1,W_1)$.
Our methods yield a new proof of Molev's cocharacter formulas.
\end{abstract}

\maketitle

\section{Introduction}

Throughout the paper, we work over a field $\k$ of characteristic zero.
The Lie algebra $W_1=\k[x]\partial_x$ of polynomial vector fields on the
affine line with the Lie bracket 
 \[
[f\partial_x,g\partial_x]=(fg'-f'g)\partial_x   
 \]
is one of the simplest examples of an infinite-dimensional
simple Lie algebra. Despite its elementary definition, the structure of the class of Lie algebras satisfying its polynomial identities has remained only partially understood. In the 1970s it was discovered that the Lie algebra $W_1$ satisfies the standard Lie identity of degree five
 \[ 
\stLie(a_1,a_2,a_3,a_4;b)= \Alt_{1,2,3,4} [a_1, [a_2,[a_3,[a_4,b]]]] =0. 
 \]
Here and below, $\Alt$ denotes the signed sum over permutations of the
indicated variables. 

This identity seems to have been found independently by
Razmyslov and Sumenkov in 1976 (both discoveries are recorded in Sumenkov's conference abstract~\cite{Sum}), by Lidski in 1977 (undergraduate research project supervised by Kirillov, unpublished), and by Bergman in 1978 (preprint \cite{ber}). The historical accounts \cite{Bah,ber,Kir89,Raz,Sum} of this discovery differ slightly in their details, but taken together, they suggest the above chronology. 

The conjecture that every Lie identity of $W_1$ follows from this identity by taking linear combinations, bracketing with arbitrary Lie polynomials, and substituting Lie polynomials was recorded, in two equivalent formulations, by Kirillov, Ovsienko and Udalova~\cite{KOU} and by Razmyslov~\cite{Raz}. The case of dimension one is exceptional in this respect. While it was shown by Bergman~\cite[Th.~2.1(1)]{ber} that the Lie algebra $W_n$ of vector fields on the $n$-dimensional affine space satisfies the identity $\mathrm{st}^{\mathrm{Lie}}_{n^2+2n+2}=0$ for every $n$ (see also a shorter grading argument in~\cite[Sec.~2.1.3]{Bah}), it was proved by Zaicev~\cite{Zai} that not all identities of $W_n$ follow from it for $n\ge 2$.

Razmyslov proved~\cite{Raz} that simple Lie algebras satisfying $\stLie$ satisfy all identities of $W_1$, and Pogudin and Razmyslov subsequently extended this assertion to semiprime Lie algebras~\cite{PR}. This leaves a notable gap: considering relatively free Lie algebras subject to $\stLie$ and $k$-step nilpotence, we see that a possible failure of the conjecture could be witnessed by a finite-dimensional nilpotent Lie algebra.
The conjecture remained open for arbitrary Lie algebras \cite[Sec.~14.3.2]{Bah}. In this paper, we settle it over fields of characteristic zero.

We shall also consider a closely related problem concerning the embedding of $W_1$ into the first Weyl algebra $A_1=\k\langle x,\partial_x\rangle/(\partial_xx-x\partial_x-1)$. While the Weyl algebra satisfies no nontrivial associative polynomial identity, there exist associative polynomials that vanish whenever their arguments are restricted to $W_1$. Such polynomials are called weak identities of the pair $(A_1,W_1)$. In particular, this pair satisfies the associative standard identity of degree three
\begin{equation}\label{eq:cubic} 
 \stw(a_1,a_2,a_3) =\Alt_{1,2,3}a_1a_2a_3=0. 
\end{equation}
Weak standard identities also arise naturally in the study
of two-sided ideals in the universal enveloping algebra of
the Witt algebra $\k[x,x^{-1}]\partial_x$, see~\cite{Pet26}. This was the original motivation of the second author for joining the present project.

In late 2025, computer experiments led the first author to conjecture that every weak identity of the pair $(A_1,W_1)$ follows from
the standard identity of degree three by multiplication on either side and substitutions of Lie polynomials. To the best of our
knowledge, this conjecture was first recorded in his recent work with Lopatin~\cite[Conj.~5.3]{DL}, as a suggestion that it might provide
an approach to the classical conjecture on Lie identities. We settle both conjectures.
\begin{theorem}\label{th:main}
Over a field of characteristic zero, all Lie identities of $W_1$ follow from the standard Lie identity of degree five, and all weak identities of the pair $(A_1,W_1)$ follow from the associative standard identity of degree three.
\end{theorem}
The first assertion, independently proved by Hao and
Chen~\cite[Th.~1.1]{HC26}, answers a question of Sartayev and
Kolesnikov~\cite{SKNov} and proves a conjecture of the first and third authors jointly with Bai and Liu~\cite[Conj.~4.1]{BDLW}, see Corollary~\ref{cor:commutators}.

In fact, the choice of the affine line in Theorem~\ref{th:main} is immaterial. The Krichever--Novikov Lie algebra of regular vector fields on any smooth affine curve satisfies precisely the same Lie identities as $W_1$ and, in its action on regular functions, the same weak identities as $(A_1,W_1)$. Indeed, both kinds of identities can be tested on finite jets in a local coordinate, and affineness allows us to prescribe arbitrary finite jets of functions and vector fields at a point.

The spaces of multilinear Lie and weak identities under consideration have long been understood from the standpoint of representation theory. In 1987, Molev~\cite{Mol} described the multilinear components of the corresponding relatively free algebras as representations of symmetric groups in terms of harmonic polynomials. Although these formulas determine the dimensions and
the irreducible constituents of the spaces of multilinear identities in every degree, they do not determine which
identities follow from identities of smaller degree. In Section~\ref{sec:molev} we give a new proof of Molev's
formulas and refine his formula for the weak cocharacters
by keeping track of the order of the differential operators.

To explain the key idea behind our proof, let us examine the weak identity $\stw$ of the pair $(A_1,W_1)$ in more detail. 
We substitute $a_i=f_i\partial_x$ in~\eqref{eq:cubic} and expand in $A_1$ with all derivatives on the right. Since
$\partial_x f=f\partial_x+f'$, the associated graded algebra
of $A_1$ with respect to the filtration by the order of
differential operators is commutative. It follows that the coefficient of $\partial_x^3$ vanishes 
in the alternating sum. To understand the
cancellation of the remaining terms, let us write
 \[
\stw(a_1,a_2,a_3) =\frac12(a_1[a_2,a_3]+a_2[a_3,a_1]+a_3[a_1,a_2]+[a_2,a_3]a_1+[a_3,a_1]a_2+[a_1,a_2]a_3).    
 \]
Since $\frac12(f(x)\partial_xg(x)\partial_x+
g(x)\partial_xf(x)\partial_x)=fg\partial_x^2+
\frac12(fg)'\partial_x$ in the Weyl algebra, a linear combination
of symmetrised products of two vector fields is completely
determined by its coefficient in front of $\partial_x^2$.
In the case of $\stw$, the vanishing of this coefficient
amounts to the elementary identity
\[
f_1(f_2f_3'-f_2'f_3)+f_2(f_3f_1'-f_3'f_1)
+f_3(f_1f_2'-f_1'f_2)=0,
\]
previously used by Molev~\cite[Eq.~(3)]{Mol}.

Recall that the Poincaré--Birkhoff--Witt (PBW) filtration of
the free associative algebra counts Lie factors in a product.
The calculation above suggests a connection between the PBW
filtration on the quotient of the free associative algebra by
weak identities of $(A_1,W_1)$ and the filtration of $A_1$
by the order of differential operators.

Each summand in the elementary identity above is the product
of the coefficient of a vector field and that of a bracket.
Our main insight is that this single identity governs relations
between products of arbitrarily many coefficients of Lie words.
To express it abstractly, for a Lie algebra $\frg$, we put
 \[
\Sint(\frg)=S(\frg)/\bigl(a\cdot [b,c]+b\cdot [c,a]+c\cdot [a,b]\mid a,b,c\in\frg\bigr).
 \]
Note that this relation is trilinear in $a,b,c$ and quadratic in the symmetric algebra, since each bracket counts as a
single factor. 
We call this quotient the \emph{integrability algebra} of $\frg$, and refer to the equation
\begin{equation}\label{eq:integrability}
a\cdot [b,c]+b\cdot [c,a]+c\cdot [a,b]=0\qquad(a,b,c\in\frg)
\end{equation}
as the \emph{integrability condition}. 

The terminology comes from the observation that evaluating
\eqref{eq:integrability} at a linear form $\lambda\in\frg^*$
gives the Frobenius integrability condition
$\lambda\wedge d\lambda=0$. For $\lambda\ne0$, this is
equivalent to $\ker\lambda$ being a Lie subalgebra. 
Thus the $\k$-points of the projective spectrum of $\Sint(\frg)$ parametrise subalgebras of codimension one in $\frg$.
Interestingly, the existence of such subalgebras (after an appropriate extension of the centroid) also plays a
central role in Razmyslov's description~\cite{Raz} of simple Lie algebras satisfying the standard identity
of degree five. In Section~\ref{sec:intersections}
we shall see how both ideals of identities in Theorem~\ref{th:main} can be recovered from the subalgebras of codimension one in a
free Lie algebra.

Let us now evaluate Lie words on generic vector fields. Linear relations between the coefficients of the resulting vector fields
are precisely Lie identities of $W_1$. Our main structural result, Theorem~\ref{th:products}, implies by polarisation that, for each
$p\geq 2$, all linear relations between products of $p$ such coefficients follow from the Lie algebra axioms and the
integrability condition~\eqref{eq:integrability}. In particular, there is no need to impose any Lie identities of $W_1$ on the
individual factors.  Indeed, in the integrability algebra of the free Lie algebra $L(X)$, every such identity vanishes as soon as it is
multiplied by any Lie element. As we shall see in Corollary~\ref{cor:nilradical}, the verbal ideal of identities
of $W_1$ coincides with the nilradical of $\Sint(L(X))$, which is concentrated in symmetric degree one and spanned
by the values of $\stLie$.

The proof of Theorem~\ref{th:products} rests on two
complementary reductions. In Section~\ref{sec:one} we show that a counterexample to
Theorem~\ref{th:products} involving as few variables as possible would give rise to a multilinear Lie identity in fewer variables
which does not follow from $\stLie$ and identities of smaller degree. Conversely, in Section~\ref{sec:two} we show that any
such Lie identity would give rise to a counterexample to Theorem~\ref{th:products} in still fewer variables. 
Remarkably, the integrability condition~\eqref{eq:integrability}, which we first encountered by examining the coefficient of
$\partial_x^2$ in $\stw$, reappears in this second reduction, this time as a consequence of $\stLie$ in an associated graded
space. In Section~\ref{sec:lie-proof} we use these two reductions to prove Theorem~\ref{th:products} and then deduce the Lie
identity assertion of Theorem~\ref{th:main}.

Recall that the conjecture on weak identities was originally
proposed as a possible approach to the conjecture on Lie
identities. In our proof we proceed in the opposite direction.
In Section~\ref{sec:weak-proof}, comparing the PBW filtration
with the filtration by the order of differential operators
allows us to reduce the weak identity assertion of
Theorem~\ref{th:main} to its Lie identity assertion and a
single calculation in five variables.

\section{Multilinear polynomials and their symbols}\label{sec:symbols}

We denote by $L(X)$ and $A(X)$ the free Lie algebra and the
free unital associative algebra on a countably infinite set
$X$. We regard $L(X)$ as the Lie
subalgebra of $A(X)$ generated by~$X$ and write
$\ad_a b=[a,b]$.
Every map $X\to W_1$ extends uniquely to a homomorphism
of unital associative algebras $A(X)\to A_1$, whose restriction
to $L(X)$ is a Lie algebra homomorphism $L(X)\to W_1$.
The \emph{weak identities} of the pair $(A_1,W_1)$ are the
elements of $A(X)$ annihilated by all such homomorphisms.
Those lying in $L(X)$ are precisely the \emph{Lie identities}
of $W_1$.

The Lie identities of $W_1$ form a \emph{verbal ideal} of
$L(X)$, that is, a Lie ideal stable under all endomorphisms
of $L(X)$. The weak identities of $(A_1,W_1)$ form a
\emph{weak $T$-ideal} of $A(X)$, that is, a two-sided ideal
stable under all endomorphisms of $A(X)$ that send generators
to elements of $L(X)$. The restriction to Lie substitutions
is essential. For instance, $\stw(x_1^2,x_2,x_3)$ is not a
weak identity, since
$\stw(\partial_x^2,x\partial_x,\partial_x)=\partial_x^3$.

We denote by $J_5$ the verbal ideal of $L(X)$ generated by
$\stLie$, and by $J_3^w$ the weak $T$-ideal of $A(X)$
generated by $\stw$. Thus $J_3^w$ is the two-sided ideal
generated by all $\stw(a,b,c)$ with $a,b,c\in L(X)$.
Theorem~\ref{th:main} asserts that $J_5$ is the ideal of
all Lie identities of $W_1$ and that $J_3^w$ is the ideal
of all weak identities of the pair $(A_1,W_1)$.

Since we are working over a field of characteristic zero, it suffices
by polarisation to consider multilinear Lie identities~\cite[Th.~4.8]{Bah}.
The same argument applies to weak identities, since polarisation uses only linear substitutions.

We use square brackets for multilinear components throughout
the paper. For each of the constructions $V(X)$ considered
below and each finite subset $I\subset X$, we denote by $V(X)[I]$
the component of degree one in each variable belonging to $I$
and degree zero in all other variables. For
$I=\{x_1,\ldots,x_n\}$ we simply write $V(X)[n]$.
The symmetric group $\sS_n$ acts on $V(X)[n]$ by permuting
the variables.  

Consider the algebra of differential polynomials
\[
 \k[u^{(j)}\mid u\in X,\ j\geq0],\qquad Du^{(j)}=u^{(j+1)}.
\]
We write $u$ for $u^{(0)}$. For any differential polynomial $f$, we put
$f^{(j)}=D^j(f)$ and also write $f'$ for~$f^{(1)}$.
Substituting $uD$ for each generator $u$ in a Lie polynomial gives a
derivation of the form $fD$, since
\[
                  [fD,gD]=(fg'-f'g)D.
\]
We call $f$ the \emph{coefficient} of the Lie polynomial.
Substituting polynomial vector fields $f_i(x)\partial_x$ for the
generators $x_i$ amounts on coefficients to the specialisation
$x_i^{(j)}\mapsto f_i^{(j)}(x)$, where the derivatives on the right
are taken with respect to~$x$.

Following Molev~\cite[p.~85]{Mol}, we encode multilinear differential
monomials on a fixed finite set $I$ of letters by ordinary monomials using
the correspondence
\[
             \prod_{u\in I}u^{(j_u)}
             \longleftrightarrow \prod_{u\in I}t_u^{j_u}.
\]
Extending this correspondence by linearity, we obtain the
\emph{symbol} of a multilinear differential polynomial. A multilinear differential polynomial vanishes
on all polynomial inputs if and only if its symbol is zero, since
the values at the origin of any finite number of successive derivatives
of a polynomial can be prescribed arbitrarily.

For a multilinear Lie polynomial $a$ we denote the symbol
of its coefficient by $P_a$ and refer to it simply as the
symbol of $a$. Thus $a$ is an identity of $W_1$ if and only
if $P_a=0$. We write
\[
               t_{x_i}=t_i,\qquad t_I=\sum_{u\in I}t_u.
\]
Ordinary multiplication of differential polynomials on disjoint
sets of letters corresponds to multiplication of symbols.
By the Leibniz rule, applying $D$ to a multilinear differential
polynomial on~$I$ multiplies its symbol by $t_I$.
Consequently, for multilinear Lie polynomials $a,b$ on
disjoint sets $I,J$ we have
\begin{equation}\label{eq:bracket}
           P_{[a,b]}=(t_J-t_I)P_aP_b.
\end{equation}

Since $P_u=1$ for every letter $u$, it follows
from~\eqref{eq:bracket} that the symbol of a multilinear
Lie polynomial in $n$ variables is homogeneous of degree
$n-1$. This gives an immediate verification of the identity
$\stLie=0$. Indeed, its symbol is homogeneous of degree four
and alternating in four variables, hence divisible by the
corresponding Vandermonde determinant of degree six.

Let us now return to the expansion of $\stw$ used in the
introduction. We shall compare the values of the two
associative polynomials $x_1[x_2,x_3]$ and $[x_2,x_3]x_1$
on the generic vector fields $a_i=x_iD$. We have
\[
\begin{aligned}
 a_1[a_2,a_3]
 &=x_1(x_2x_3'-x_2'x_3)D^2
   +x_1(x_2x_3'-x_2'x_3)'D,\\
 [a_2,a_3]a_1
 &=x_1(x_2x_3'-x_2'x_3)D^2
   +x_1'(x_2x_3'-x_2'x_3)D.
\end{aligned}
\]
In both compositions the coefficient of $D^2$ is the product
of the coefficients of the Lie polynomials $x_1$ and
$[x_2,x_3]$. Its symbol is therefore
$P_{x_1}P_{[x_2,x_3]}=t_3-t_2$: multiplying by a new undifferentiated
letter $u$ adds an extra variable $t_u$; the symbol remains
unchanged. The coefficients of $D$ have symbols
$(t_2+t_3)(t_3-t_2)$ and $t_1(t_3-t_2)$, respectively.
Taking the difference, we obtain
\[
 P_{[x_1,[x_2,x_3]]}=(t_2+t_3-t_1)(t_3-t_2),
\]
in agreement with~\eqref{eq:bracket}.

\section{The integrability algebra}\label{sec:integrability}

The \emph{integrability algebra} of a Lie algebra $\frg$ is obtained by
imposing the quadratic relations~\eqref{eq:integrability} on~$S(\frg)$.
We shall use $\cdot$ for multiplication in $S(\frg)$ and its
quotients, occasionally omitting it when no confusion can arise. 
Thus, writing
\[
             \rho(a,b,c)=a\cdot [b,c]+b\cdot [c,a]+c\cdot [a,b],
\]
where the products are taken in the symmetric algebra, we have
\[
 \Iint(\frg)=\bigl(\rho(a,b,c)\mid a,b,c\in\frg\bigr)\subseteq S(\frg),
 \qquad \Sint(\frg)=S(\frg)/\Iint(\frg).
\]
The expansion of $\stw$ in the introduction shows that the PBW
symmetrisation map $S(\frg)\to U(\frg)$ sends $\rho(a,b,c)$ to
$\stw(a,b,c)$.
The algebra $\Sint(\frg)$ inherits the grading of the symmetric algebra.
We denote by $\Sint^p(\frg)$ the image of $S^p(\frg)$ in $\Sint(\frg)$.
In particular, $\Sint^0(\frg)=\k$ and $\Sint^1(\frg)=\frg$.
For any Lie algebra homomorphism $\varphi\colon\frg\to\mathfrak h$,
the map $S(\varphi)$ sends $\rho(a,b,c)$ to
$\rho(\varphi(a),\varphi(b),\varphi(c))$ and hence induces a graded
algebra homomorphism $\Sint(\varphi)\colon\Sint(\frg)\to\Sint(\mathfrak h)$.

Let us explain the terminology in more detail. We use the convention for which the
Chevalley--Eilenberg differential of a linear form $\lambda$ on $\frg$
is given by $d\lambda(a,b)=\lambda([a,b])$. 
The value of $\rho(a,b,c)$ at $\lambda$ is $(\lambda\wedge d\lambda)(a,b,c)$. Thus our equations express the
Frobenius integrability condition $\lambda\wedge d\lambda\equiv0$.
For $\lambda\ne0$, this is equivalent to $\ker\lambda$ being a Lie
subalgebra. Indeed, choosing $e\in\frg$ with $\lambda(e)=1$, we have
$\frg=\k e\oplus\ker\lambda$. Since $\lambda\wedge d\lambda$ vanishes
on triples of elements of $\ker\lambda$, it suffices to observe that
\[
 (\lambda\wedge d\lambda)(e,a,b)=\lambda([a,b])
                    \qquad\text{for }a,b\in\ker\lambda.
\]

Consequently, the $\k$-points of $\operatorname{Spec}\Sint(\frg)$ are
the zero form and the nonzero linear forms whose kernels are Lie
subalgebras. Passing to the projective spectrum, we obtain a one-to-one
correspondence between the $\k$-points of $\Proj\Sint(\frg)$ and the
Lie subalgebras of codimension one in~$\frg$. For the finite-dimensional
complex case, see also Pereira and Perrone~\cite[Sec.~4.1]{PP}.

In Section~\ref{sec:chart} we shall use the affine chart of
$\Proj\Sint(\frg)$ determined by a nonzero element $e\in\frg$.
It corresponds to the subalgebras of codimension one which do not
contain $e$. Each such subalgebra is the kernel of a unique linear form
$\lambda$ satisfying $\lambda(e)=1$. 
The coordinate algebra of this chart is
\[
  \bigl(\Sint(\frg)[e^{-1}]\bigr)_0
  \xrightarrow{\ \sim\ }\Sint(\frg)/(e-1),
  \qquad b/e^r\longmapsto b\bmod(e-1).
\]
 Restricting the quotient map to $\frg$, we
obtain the \emph{universal linear form}
 \[
\alpha_e\colon\frg\longrightarrow\Sint(\frg)/(e-1)
 \]
normalised by $\alpha_e(e)=1$. At the point of this chart represented
by a linear form $\lambda$ with $\lambda(e)=1$, the function
$\alpha_e(a)$ takes the value $\lambda(a)$.

\begin{remark}\label{rem:intW1}
In studying the identities of $W_1$, we shall need the
integrability algebra of the free Lie algebra. As an 
example, let us compute the integrability algebra of $W_1$
itself. 
The vector fields in $W_1$ vanishing at a given point
$a\in\k$ of the affine line form a Lie subalgebra of codimension one.
The corresponding nonzero linear forms are
\[
           f(x)\partial_x\longmapsto c f(a),\qquad c\in\k^\times.
\]
In the terminology of Petukhov and Sierra~\cite[Def.~3.0.2]{PS}, these
are the one-point local functions of order zero. 

Let us now regard $a$ and $c$ as indeterminates. As we saw in
the introduction, replacing each vector field by its coefficient
turns the integrability condition~\eqref{eq:integrability} into
a polynomial identity. Since this condition is homogeneous of
degree two, multiplying all the coefficients by $c$ merely
introduces a common factor of $c^2$. We claim that the resulting
homomorphism
\[
  \Sint(W_1)\longrightarrow \k\oplus c\k[a,c],\qquad
  f(x)\partial_x\longmapsto cf(a),
\]
is an isomorphism of graded algebras, where the grading on the
right is by degree in $c$.

Indeed, in $\Sint(W_1)$ we have
\[
  (f\partial_x)\cdot(g\partial_x)=\partial_x\cdot(fg\partial_x).
\]
To see this, choose $G\in\k[x]$ with $G'=g$. The relation
$\rho(\partial_x,f\partial_x,G\partial_x)=0$ says precisely that
the difference between the two sides is unchanged if we replace
$f$ and $g$ by $f'$ and $G$, respectively. The assertion follows
by induction on $\deg f$. Thus every element of $\Sint^p(W_1)$,
$p\geq1$, can be written as a product of $p-1$ copies of
$\partial_x$ and a single vector field $f(x)\partial_x$. Its
image is $c^pf(a)$, proving our claim.

Since $(f\partial_x)^2=\partial_x\cdot(f^2\partial_x)$, every
homogeneous prime ideal containing $\partial_x$ contains the
augmentation ideal. Hence the chart $\partial_x\ne0$ covers
$\Proj\Sint(W_1)$. The coordinate algebra of this chart is
obtained by setting $\partial_x=1$, which under the above
isomorphism amounts to setting $c=1$. Evaluation at $c=1$
induces an isomorphism
\[
 (\k\oplus c\k[a,c])/(c-1)\xrightarrow{\ \sim\ }\k[a]
\]
with inverse $f(a)\mapsto cf(a)\bmod(c-1)$. Thus
$\Proj\Sint(W_1)$ is the affine line, and the universal
linear form is given by
\[
 \alpha_{\partial_x}(f(x)\partial_x)=f(a).
\]

In particular, every Lie subalgebra of codimension one in $W_1$
is of the form $(x-a_0)\k[x]\partial_x$ for a unique $a_0\in\k$.
For algebraically closed $\k$, this also follows from a result
of Buzaglo~\cite[Prop.~3.6]{Buz} on subalgebras of finite
codimension. For Laurent polynomial vector fields, see
Petukhov and Sierra~\cite[Prop.~3.2.7]{PS}.
\end{remark}

\subsection{The effect of the standard Lie identity}\label{sec:standard}

We shall show that, for $p\geq2$, the product of $p$ elements
of $L(X)$ in $\Sint(L(X))$ depends only on the classes of the
factors modulo $J_5$. We shall deduce this from a statement
valid for every Lie algebra $\frg$. In $\Sint(\frg)$, every
value of $\stLie$ annihilates the component of symmetric degree
one.

This last assertion has a dual formulation. Recall that a
commutative $2$-cocycle on $\frg$ is a symmetric bilinear form
$\psi$ satisfying $\sum_{\cyc(a,b,c)}\psi(a,[b,c])=0$.
By the definition of $\Sint(\frg)$, these are precisely the forms
$\psi(a,b)=\ell(a\cdot b)$ with $\ell\in(\Sint^2(\frg))^*$.
Our assertion is therefore equivalent to saying that every such
cocycle vanishes whenever one argument is a value of $\stLie$.
This follows from the argument of Dzhumadil'daev and
Zusmanovich~\cite[Prop.~1.1 and proof of Lemma~2.1]{DZ}.
We give a direct self-contained proof.

For $a\in\frg$, we extend $\ad_a$ to $S(\frg)$ by the Leibniz
rule. By the Jacobi identity,
\[
 \ad_a\rho(b,c,u)=
 \rho([a,b],c,u)+\rho(b,[a,c],u)+\rho(b,c,[a,u]).
\]
Hence $\ad_a$ preserves $\Iint(\frg)$ and descends to a
derivation of $\Sint(\frg)$.

We shall use
the integrability condition in the form
\begin{equation}\label{eq:inter}
             a\cdot [b,u]-b\cdot [a,u]=-[a,b]\cdot u
\end{equation}
and the two further relations
\begin{equation}\label{eq:cyclic}
 \sum_{\cyc(a,b,c)}[a,b]\cdot [c,u]=0,\qquad
 \sum_{\cyc(a,b,c)}a\cdot [[b,c],u]=0 .
\end{equation}
Indeed, by the Jacobi identity, the cyclic sum of $\rho(a,b,[c,u])$
is the sum of the two left-hand sides of~\eqref{eq:cyclic}, and
the cyclic sum of $\rho(a,[b,c],u)$ is the second minus the first.
For vector fields on the line, the second relation
in~\eqref{eq:cyclic} already appears in Molev's
paper~\cite[Eq.~(4)]{Mol}.

\begin{lemma}\label{lem:annihilator}
For any Lie algebra $\frg$ and all $a_1,a_2,a_3,a_4,b,c\in\frg$,
we have
\[
 \stLie(a_1,a_2,a_3,a_4;b)\cdot c=0\quad\text{in }\Sint^2(\frg).
\]
In particular, $J_5\cdot L(X)=0$ in $\Sint(L(X))$.
\end{lemma}

\begin{proof}
Put $u=[a_2,a_3]$ and $v=[a_4,b]$. By the Jacobi identity,
$[u,v]=[a_2,[a_3,v]]-[a_3,[a_2,v]]$. Since interchanging
$a_2$ and $a_3$ changes the sign of the full alternation, we obtain
\[
 2\stLie(a_1,a_2,a_3,a_4;b)\cdot c
 =\Alt_{1,2,3,4}\bigl(c\cdot[a_1,[u,v]]\bigr).
\]
By~\eqref{eq:inter} and the Leibniz rule,
\[
 c\cdot[a_1,[u,v]]
 =a_1\cdot[c,[u,v]]+[a_1,c]\cdot[u,v]
 =\ad_c(a_1\cdot[u,v])+2[a_1,c]\cdot[u,v].
\]
The term involving $\ad_c$ vanishes upon alternation in
$a_1,a_2,a_3$, since $v$ is independent of these variables and
\[
 \Alt_{1,2,3}(a_1\cdot[u,v])
 =2\sum_{\cyc(a_1,a_2,a_3)}a_1\cdot[[a_2,a_3],v]=0
\]
by the second relation of~\eqref{eq:cyclic}.

Putting $h=[a_1,c]$ and cancelling the factor of two, we obtain
\[
 \stLie(a_1,a_2,a_3,a_4;b)\cdot c
 =\Alt_{1,2,3,4}\bigl(h\cdot[u,v]\bigr).
\]
We shall show that the three summands of $\rho(h,u,v)$ have
the same alternation in $a_1,\ldots,a_4$. Since their sum
vanishes by~\eqref{eq:integrability}, this will suffice.

By the Leibniz rule, the differences of consecutive summands are
\begin{equation}\label{eq:derivations}
 \ad_v(h\cdot u)=u\cdot[v,h]-h\cdot[u,v],\qquad 
 \ad_h(u\cdot v)=v\cdot[h,u]-u\cdot[v,h].
\end{equation}
Applying the first relation of~\eqref{eq:cyclic} to
$(a_1,a_2,a_3,c)$ and $(a_2,a_3,a_4,b)$, respectively, we obtain
\[
 \Alt_{1,2,3}(h\cdot u)=0,\qquad
 \Alt_{2,3,4}(u\cdot v)=0.
\]
Since $v$ is fixed under permutations of $a_1,a_2,a_3$ and
$h$ under permutations of $a_2,a_3,a_4$, both left-hand sides
of~\eqref{eq:derivations} vanish under the full alternation.
Hence the three summands of $\rho(h,u,v)$ have the same
alternation, as required.

In $L(X)$, the span of the values of $\stLie$ is stable under
Lie substitutions. It is also an ideal, since applying an adjoint
to a value of $\stLie$ amounts to letting it act on each of the
five arguments in turn and adding the results. Thus this span
is $J_5$, and the second assertion follows.
\end{proof}

\subsection{Products of coefficients of free Lie words}\label{sec:products}

Our aim is to show that, for each $p\geq2$, all linear relations
between multilinear products of $p$ coefficients of Lie words in
generic vector fields follow from the Lie algebra axioms and the
integrability condition~\eqref{eq:integrability}.

Recall from Section~\ref{sec:symbols} that substituting $uD$ for
each generator $u\in X$ in a Lie polynomial gives a derivation
$fD$. Taking the coefficient $f$ defines a linear map from $L(X)$
to the algebra of differential polynomials. We extend this map
multiplicatively to $S(L(X))$. If $a,b,c\in L(X)$ have coefficients
$f,g,h$, respectively, then $\rho(a,b,c)$ is sent to
\[
 f(gh'-g'h)+g(hf'-h'f)+h(fg'-f'g)=0.
\]
Thus the resulting homomorphism factors as
\[
 S(L(X))\xrightarrow{\ \pi\ }\Sint(L(X))
 \xrightarrow{\ \Phi\ }\k[u^{(j)}\mid u\in X,\ j\geq0],
\]
where $\pi$ is the quotient map. We call $\Phi$ the
\emph{coefficient homomorphism}.

To keep track of the number of Lie factors, we give $u^{(j)}$
weight $1-j$. Each $u\in X$ has weight one and $D$ lowers
weight by one. Hence $fg'-f'g$ has weight one whenever $f$
and $g$ do. It follows that the coefficient of every Lie word
has weight one, so $\Phi$ takes symmetric degree $p$ to weight $p$.

Let $I$ be a finite subset of $X$ and let $p\geq1$. The space
$S^p(L(X))[I]$ is spanned by commutative products $a_1\cdots a_p$
of multilinear Lie words on the blocks of a partition of $I$
into $p$ nonempty subsets. For $p\geq2$, the multigrading
by the letters of $X$ shows that the kernel of the quotient map
$S^p(L(X))[I]\to\Sint^p(L(X))[I]$ is spanned by the products
$\rho(a,b,c)\cdot a_1\cdots a_{p-2}$, where $a,b,c,a_1,\ldots,a_{p-2}$
are multilinear Lie words on the blocks of a partition of $I$.

For $U\in\Sint^p(L(X))[I]$, we denote by $P_U$ the symbol of
the multilinear differential polynomial $\Phi(U)$. We call $P_U$
the \emph{symbol} of $U$, in agreement with the notation of
Section~\ref{sec:symbols} for $p=1$. Since the Lie words $a_1,\ldots,a_p$
in a multilinear product involve disjoint sets of letters, we have
$P_{a_1\cdots a_p}=P_{a_1}\cdots P_{a_p}$. For instance,
returning to the example at the end of Section~\ref{sec:symbols},
we obtain
\[
 x_1\cdot[x_2,x_3]\overset{\Phi}{\longmapsto}
 x_1(x_2x_3'-x_2'x_3)\longmapsto t_3-t_2.
\]

Each monomial $\prod_{u\in I}u^{(j_u)}$ in $\Phi(U)$ has weight
$p$, so its total differential degree $\sum_{u\in I}j_u$ is
$|I|-p$. Thus $P_U$ is homogeneous of degree $|I|-p$. We write
$\k[t_u\mid u\in I]_d$ for the homogeneous component of degree
$d$, understood to be zero for $d<0$. Since passing to symbols
on a fixed set of letters is injective, our assertion about
relations between products of coefficients amounts to the
following theorem.

\begin{theorem}\label{th:products}
For every finite subset $I\subset X$, the symbol map
\begin{equation}\label{eq:ev}
 \Sint^p(L(X))[I]\longrightarrow\k[t_u\mid u\in I]_{|I|-p},
 \qquad U\longmapsto P_U
\end{equation}
is injective for $p\geq2$.
\end{theorem}

For $p=1$ the kernel of~\eqref{eq:ev} consists precisely of the
multilinear Lie identities of $W_1$ on $I$, by the criterion for
the vanishing of a multilinear differential polynomial in
Section~\ref{sec:symbols}. For instance, in arity five it contains
$\stLie(x_1,x_2,x_3,x_4;x_5)$, which is nonzero in $L(X)$ since
the coefficient of $x_1x_2x_3x_4x_5$ in its associative expansion
is~$1$.

Let $g\in L(X)[I]$ be a Lie identity of $W_1$ and let
$e\in X\setminus I$. Since $P_e=1$, we have $P_{e\cdot g}=P_g=0$.
Thus $e\cdot g$ would be a counterexample to
Theorem~\ref{th:products} if it were nonzero in
$\Sint^2(L(X))[I\sqcup\{e\}]$. By Lemma~\ref{lem:annihilator},
$e\cdot g=0$ whenever $g\in J_5$.

Suppose that Theorem~\ref{th:products} holds on $I$.
If $g$ is obtained by substituting a bracket into a multilinear
Lie identity $h$ of $W_1$ in $|I|-1$ variables distinct from $e$,
then $P_{e\cdot h}=0$. Since $e\cdot h$ involves $|I|$ variables,
our hypothesis gives $e\cdot h=0$ after relabelling.
The same substitution, fixing $e$, gives $e\cdot g=0$, since
Lie substitutions act on $\Sint(L(X))$. It follows by
linearity that if $e\cdot g\ne0$, then $g$ must be new in the
following sense.

\begin{definition}\label{def:new-identity}
A multilinear Lie identity of $W_1$ in $n$ variables is called
\emph{new} if, modulo $J_5$, it cannot be written as a linear
combination of identities obtained from multilinear Lie
identities of $W_1$ in $n-1$ variables by replacing one variable
by a bracket of two letters and relabelling the resulting
$n$ variables.
\end{definition}

Bracketing an identity $h$ with an additional variable $z$ is
already covered by this definition. Indeed, $\ad_z h$ is the
sum obtained by replacing each variable $x$ of $h$ in turn
by $[z,x]$.

In Section~\ref{sec:one} we shall show that if
Theorem~\ref{th:products} holds on $I$, every counterexample on
$I\sqcup\{e\}$ must occur for $p=2$ and be of the form $e\cdot g$
for a new Lie identity $g$ of $W_1$ on $I$. In
Section~\ref{sec:two} we shall show that a new Lie identity of
$W_1$ forces a failure of Theorem~\ref{th:products} in two fewer
variables. Thus a first failure in $n$ variables would yield a
new Lie identity in $n-1$ variables and hence a counterexample
in $n-3$ variables.
In Section~\ref{sec:lie-proof} we use these two reductions to
prove Theorem~\ref{th:products} and deduce the Lie identity
assertion of Theorem~\ref{th:main}. Once the Lie identity assertion is established,
Proposition~\ref{prop:pbw} reduces the proof of the weak identity
assertion to checking that $\stLie$, viewed as an associative
polynomial, belongs to $J_3^w$. We carry out this calculation
in Section~\ref{sec:weak-proof}.

\section{Products with a distinguished variable}\label{sec:one}

Let $I$ be a finite set of variables and let us take a new variable $e\notin I$. We shall examine the highest derivative of the coefficient of the
vector field substituted for $e$. 

Fix $p\geq2$. We filter $\Sint^p(L(X))[I\sqcup\{e\}]$ by the number of
adjoints in the factor containing $e$. More precisely, we put
$F_{-1}[I\sqcup\{e\}]=0$ and let $F_s[I\sqcup\{e\}]$ be the linear span of the elements
\[
 a_1\cdots a_{p-1}\cdot 
 (\ad_{b_1}\cdots\ad_{b_j}e),
 \qquad 0\leq j\leq s,
\]
where the $a_i$ and $b_i$ are multilinear Lie words on disjoint nonempty sets
partitioning $I$. Each $b_i$ may itself be a Lie word in arbitrarily
many variables. For instance, $\ad_{[b,c]}$ counts as one adjoint.
To see that the filtration is exhaustive, follow the path from
$e$ to the root of the bracket monomial containing it.

This filtration was independently found by Hao and
Chen~\cite[proof of Lemma~3.1]{HC26}, who impose $\stLie$
on the individual Lie factors from the outset. Since $p\geq2$,
Lemma~\ref{lem:annihilator} shows that imposing these additional
relations leaves every term of the filtration unchanged.

For $j=s$, taking the coefficient of $t_e^s$ in the symbol eliminates $e$ and gives the symbol of the product
$a_1\cdots a_{p-1}\cdot b_1\cdots b_s$. The point of the following lemma is that the integrability condition~\eqref{eq:integrability} makes the $a_i$
and the $b_j$ interchangeable already in the associated graded space.

\begin{lemma}\label{lem:productsgr}
For $s\geq0$, there is a well-defined surjection
\begin{equation}\label{eq:productsgr}
 \Sint^{p+s-1}(L(X))[I]\twoheadrightarrow F_s[I\sqcup\{e\}]/F_{s-1}[I\sqcup\{e\}],
 \end{equation}
sending $a_1\cdots a_{p-1}\cdot b_1\cdots b_s$ to $a_1\cdots a_{p-1}\cdot \ad_{b_1}\cdots\ad_{b_s}e$.
Its composite with taking the coefficient
of $t_e^s$ in the symbol is the map~\eqref{eq:ev} for $p+s-1$
factors on $I$.
\end{lemma}

For instance, take $p=2$, $s=1$, $I=\{x_1,x_2\}$ and $e=x_3$.
The image of $x_1\cdot x_2$ may be represented by either
$x_1\cdot [x_2,x_3]$ or $x_2\cdot [x_1,x_3]$.
Their difference is $-[x_1,x_2]\cdot x_3\in F_0[I\sqcup\{x_3\}]$,
and their symbols $t_3-t_2$ and $t_3-t_1$ have the same
coefficient of $t_3$, namely the symbol of $x_1\cdot x_2$.

\begin{proof}
For $s=0$ the map simply multiplies by $e$. Suppose $s\geq1$.
To establish that the map is well defined, we shall first prove
symmetry in all $p+s-1$ factors and then check compatibility with
the integrability condition~\eqref{eq:integrability}. Surjectivity
will follow from the definition of the filtration.

The symmetry in the $a_i$ is clear. The symmetry in the $b_j$ follows
from the Jacobi identity
\begin{equation}\label{eq:adjoints}
 \ad_b\ad_c-\ad_c\ad_b=\ad_{[b,c]},
\end{equation}
since interchanging two consecutive adjoints changes the expression
by a term with one fewer adjoint. 
To interchange an $a_i$ and a $b_j$, it therefore suffices to
interchange the last outside factor $a_{p-1}$ and the first
factor $b_1$ in the string of adjoints. For this, take
$u=\ad_{b_2}\cdots\ad_{b_s}e$ in~\eqref{eq:inter}. We obtain
\[
 a_{p-1}\cdot [b_1,u]-b_1\cdot [a_{p-1},u]=-[a_{p-1},b_1]\cdot u.
\]
After multiplication by $a_1\cdots a_{p-2}$, the right-hand side
belongs to $F_{s-1}[I\sqcup\{e\}]$.

We have thus obtained a linear map on $S^{p+s-1}(L(X))[I]$.
To show that it factors through the integrability algebra, it remains
to verify that it annihilates every multilinear product of
$\rho(a,b,c)$ with $p+s-3$ further Lie words.
By the symmetry just established, we may put the two factors
in each summand of $\rho(a,b,c)$ in the positions occupied by
$a_{p-1}$ and $b_1$, keeping the remaining factors fixed.
Here we use $p\geq2$, which guarantees the availability of an
outside factor. The required equality is
\[
 a\cdot [[b,c],u]+b\cdot [[c,a],u]+c\cdot [[a,b],u]=0,
\]
which holds even before passing to the associated graded,
by~\eqref{eq:cyclic}.

Finally, let us verify the assertion about symbols.
By~\eqref{eq:bracket}, each adjoint contributes at most one
power of $t_e$. To obtain $t_e^s$ we must choose this term
in each of the $s$ brackets. Thus this coefficient vanishes on
$F_{s-1}[I\sqcup\{e\}]$ and takes the value $P_{a_1}\cdots P_{a_{p-1}} P_{b_1}\cdots P_{b_s}$ on the
image of $a_1\cdots a_{p-1}\cdot b_1\cdots b_s$, as required.
\end{proof}

\begin{corollary}\label{cor:one}
Assume that Theorem~\ref{th:products} holds for a given finite set $I$.
If a nonzero element $U$ of $\Sint^p(L(X))[I\sqcup\{e\}]$ with
$p\geq2$ satisfies $P_U=0$, then $p=2$ and $U=e\cdot g$, where $g$ is
a new multilinear Lie identity of $W_1$ on $I$.
\end{corollary}

\begin{proof}
Let $s$ be the least integer such that $U\in F_s[I\sqcup\{e\}]$.
The class of $U$ modulo $F_{s-1}[I\sqcup\{e\}]$ is then nonzero.
By Lemma~\ref{lem:productsgr}, this class has a preimage
$g\in\Sint^{p+s-1}(L(X))[I]$ under~\eqref{eq:productsgr}
satisfying
\[
 P_g=[t_e^s]P_U=0.
\]
Since $g\ne0$, our hypothesis on $I$ forces $p+s-1=1$,
whence $p=2$ and $s=0$.

Now $g\in L(X)[I]$, so $P_g=0$ means that $g$ is a Lie identity
of $W_1$. For $s=0$ the map~\eqref{eq:productsgr} is
multiplication by $e$ and $F_{-1}[I\sqcup\{e\}]=0$.
Thus $U=e\cdot g\ne0$, and the argument preceding
Definition~\ref{def:new-identity} shows that $g$ is new.
\end{proof}

\section{Alternation in two variables}\label{sec:two}

We shall now prove the second of the two reductions outlined in
Section~\ref{sec:products}, which will allow us to rule out the new Lie
identities arising in Corollary~\ref{cor:one}. Once Theorem~\ref{th:products} is established, the following
proposition will also yield the Lie identity assertion of
Theorem~\ref{th:main} by induction on the number of variables.

\begin{proposition}\label{prop:reduction}
Assume that Theorem~\ref{th:products} holds for a finite set $I$ of $n-2\ge 0$ variables. Then there are no new multilinear Lie identities of $W_1$ in the $n$ variables $I\sqcup\{y,z\}$. 
\end{proposition}

It suffices to show that, modulo $J_5$, the difference between a
multilinear Lie identity and its image under a transposition is
obtained by substituting a bracket into an identity in one fewer
variable. Indeed, the span of the identities obtained in this way is stable
under permutations. Since transpositions generate $\sS_n$, our
identity is then congruent, modulo $J_5$ and this span, to its
full symmetrisation divided by $n!$. The full symmetrisation of
each Lie monomial vanishes, since interchanging the two letters
in an innermost bracket changes its sign.
The difference corresponding to the transposition $(y\,z)$ is
alternating in $y,z$ and has zero symbol.

Let $a$ be a new variable and let $h$ be a multilinear Lie polynomial on $I\sqcup\{a\}$. Substituting $[y,z]$ for $a$,
we obtain
\[
 P_{h|_{a=[y,z]}}=(t_z-t_y)P_h\big|_{t_a=t_y+t_z}.
\]
Indeed, each differentiation of the coefficient of $[y,z]$
multiplies its symbol by $t_y+t_z$.
Put $\tau=t_y+t_z$ and use $\tau,t_z$ as coordinates. In these
coordinates the right-hand side is
$(2t_z-\tau)P_h\big|_{t_a=\tau}$. Thus varying $t_z$ with $\tau$
fixed affects only the linear factor contributed by the bracket,
so the degree in $t_z$ is at most one.
Under the hypothesis of
Proposition~\ref{prop:reduction}, we shall see that this bound
forces a Lie polynomial alternating in $y,z$ to factor through
the bracket modulo $J_5$.

To pass from products of coefficients back to Lie words, Hao and
Chen first reduce the problem to operators of order zero in one
distinguished input, which act as multiplication by linear
combinations of Wronskians~\cite[Lemma~2.2 and \S4]{HC26}.
Distinguishing two inputs and varying their symbol variables
while keeping their sum fixed allows us to bypass this reduction.

\subsection{The middle and outside factors}
We work in $L(X)/J_5$, where evaluation on vector fields, and hence
the symbol, is well defined. Every multilinear Lie polynomial in
our variables is a linear combination of words
\begin{equation}\label{eq:two-word}
 w=\ad_{a_1}\cdots\ad_{a_m}[y,\ad_{b_1}\cdots\ad_{b_q}z],
\end{equation}
where the $a_i,b_j$ are multilinear Lie words on disjoint nonempty sets
partitioning $I$. Either string of adjoints may be empty.
Indeed, we may first write any bracket monomial
as a string of adjoints applied to $z$ and then expand the adjoints
of brackets by~\eqref{eq:adjoints} until $y$ occurs on its own.
We call the $b_j$ the \emph{middle factors} and the $a_i$ the
\emph{outside factors}.

We filter the multilinear component by
the pair $(q,m)$, ordered lexicographically. Thus in degree
$(q,m)$ we consider words with $q$ middle and $m$ outside factors
modulo the span of all words with fewer middle factors and all
words with the same number of middle factors but fewer outside
factors. 
After the substitution $t_y=\tau-t_z$, the outside adjoints
contribute no powers of $t_z$, since they act on words
containing both $y$ and $z$.
Each middle adjoint and the bracket with $y$ can contribute one
power of $t_z$. Once we have obtained $t_z^{q+1}$ in this way,
only the outside adjoints can contribute powers of $\tau$.
This lexicographic order implements the order of extraction of leading 
coefficients in symbols, first in $t_z$ and then in $\tau$.

Our aim is to eliminate words with at least two middle factors from
a representative of a Lie identity modulo $J_5$. For words with at
most one middle factor, the Jacobi identity already ensures that
their alternation in $y,z$ factors through $[y,z]$.
As in Lemma~\ref{lem:productsgr}, we shall first obtain a
surjection from a multilinear component of the integrability
algebra, this time using the standard Lie identity of degree five.
In Section~\ref{sec:leading-coefficient}, we shall then recover
twice the symbol of the product $a_1\cdots a_m\cdot b_1\cdots b_q$ by taking a leading
coefficient.

\begin{lemma}\label{lem:middle}
For $q\geq2$ the assignment
\[
             a_1\cdots a_m\cdot b_1\cdots b_q\longmapsto \ad_{a_1}\cdots\ad_{a_m}[y,\ad_{b_1}\cdots\ad_{b_q}z]
\]
induces a surjection from $\Sint^{q+m}(L(X))[I]$ onto the component
of degree $(q,m)$ of the associated graded space.
\end{lemma}

\begin{proof}
By \eqref{eq:adjoints}, interchanging two neighbouring adjoints within either string changes the word by a term of
lower filtration degree. It remains
to interchange two factors across $y$. Once this is done, we can
check the integrability condition~\eqref{eq:integrability} in two consecutive middle positions.
We shall use two placements of the distinguished variables in the
standard identity of degree five. We shall obtain the interchange across $y$ in degree $(2,1)$ and
the integrability condition in degree $(2,0)$. At the end of the proof, we shall explain how to add
the remaining factors.

Already in the free Lie algebra, grouping the terms of the
alternation into the three pairings of four letters gives
\begin{equation}\label{eq:pairings}
 \stLie(a,b,c,d;u)=\sum_{\cyc(a,b,c)}
 \bigl(\ad_{[a,b]}\ad_{[c,d]}+\ad_{[c,d]}\ad_{[a,b]}\bigr)u .
\end{equation}
Indeed, alternating within each pair gives a commutator of adjoints,
and interchanging the pairs has positive sign.

First consider $\stLie(a,b,y,z;c)$, with $a$, $b$, $c$ multilinear Lie words on disjoint subsets of~$I$. The two terms involving
$\ad_{[y,z]}$ have no middle factors, since
\[
 (\ad_{[a,b]}\ad_{[y,z]}+\ad_{[y,z]}\ad_{[a,b]})c
              =-[[a,b],[c,[y,z]]]-[[[a,b],c],[y,z]].
\]
The remaining terms are obtained by applying $-\Alt_{a,b}$ to
\begin{align*}
 &(\ad_{[a,y]}\ad_{[b,z]}+\ad_{[b,z]}\ad_{[a,y]})c= [c,[[a,y],[b,z]]]-2[[a,y],[c,[b,z]]]\\
 &\qquad= [c,[a,[y,[b,z]]]]-[c,[y,[a,[b,z]]]]
-2[a,[y,[c,[b,z]]]]+2[y,[a,[c,[b,z]]]].
\end{align*}

Let us examine these four words after alternation in $a,b$. The
first has only one middle factor, and in the second the two middle
factors combine into $[a,b]$. The last word has three middle factors.
Interchanging neighbours, we get
\[
 [y,[a,[c,[b,z]]]]-[y,[b,[c,[a,z]]]]
  =[y,[[a,c],[b,z]]]+[y,[c,[[a,b],z]]]+[y,[[c,b],[a,z]]],
\]
a sum of words of degree $(2,0)$. 
Thus only the third of the original four words contributes
in degree $(2,1)$. Interchanging $c$ and $b$ in the middle and
restoring the minus sign in front of $\Alt_{a,b}$, we obtain in
this degree
\begin{equation}\label{eq:across}
 0=\stLie(a,b,y,z;c)\equiv
 2\bigl([a,[y,[b,[c,z]]]]-[b,[y,[a,[c,z]]]]\bigr).
\end{equation}

To obtain the integrability condition~\eqref{eq:integrability}
in degree $(2,0)$, consider $\stLie(a,b,c,y;z)$. By~\eqref{eq:pairings} this is the
cyclic sum over $a,b,c$ of
\[
 \begin{aligned}
 &(\ad_{[a,b]}\ad_{[c,y]}+\ad_{[c,y]}\ad_{[a,b]})z\\
 &\qquad=[[a,b],[c,[y,z]]]-[[a,b],[y,[c,z]]]
          +[c,[y,[[a,b],z]]]-[y,[c,[[a,b],z]]].
 \end{aligned}
\]
Only the last word has two middle factors. Consequently, in degree
$(2,0)$ we obtain
\begin{equation}\label{eq:middle}
 0=\stLie(a,b,c,y;z)\equiv-\sum_{\cyc(a,b,c)}[y,[c,[[a,b],z]]].
\end{equation}
The two middle factors in the displayed summand are $c$ and
$[a,b]$, and the cyclic sum of their products is precisely
$\rho(a,b,c)$.

To see that these calculations suffice in every degree, observe that
in both expansions we have written every term as a word of the form~\eqref{eq:two-word} ending in $z$. 
Replacing $z$ by a string of adjoints applied
to $z$ adds the same number of middle factors to every word.
Applying further outer adjoints adds the same number of outside
factors. Both operations preserve strict inequalities between the
filtration degrees. We perform them on the displayed expansions
before passing to the associated graded.

Thus, adding $q-2$ middle factors and $m-1$ outside factors
in~\eqref{eq:across} interchanges the last outside factor and the
first middle one whenever $m\geq1$. Adding $q-2$ middle factors
and $m$ outside factors in~\eqref{eq:middle} gives the integrability
condition in the first two middle positions, also when $m=0$.
This proves that the map is well defined. Surjectivity follows
from the definition of the filtration.
\end{proof}

\subsection{Taking the leading coefficient}\label{sec:leading-coefficient}
 Under the
hypothesis of Proposition~\ref{prop:reduction}, we shall show that,
for $q\geq2$, taking the coefficient of $\tau^m t_z^{q+1}$ in the
symbol induces an injective map on the component of degree $(q,m)$
of the associated graded space.
Let us first return to the two words in~\eqref{eq:across},
taking $a,b,c$ to be individual letters. For the first of
these words, $w=[a,[y,[b,[c,z]]]]$, we have
\begin{gather*}
 P_w=(\tau+t_b+t_c-t_a)(2t_z-\tau+t_b+t_c)
     (t_z+t_c-t_b)(t_z-t_c),\\
 [t_z^3]P_w=2(\tau+t_b+t_c-t_a),\qquad
 [\tau t_z^3]P_w=2.
\end{gather*}
The first coefficient still distinguishes the two words,
which are obtained from one another by interchanging $a$ and $b$.
The second is the same for both, in agreement with their
equality in degree $(2,1)$ of the associated graded space.

Consider now an arbitrary word $w$ as in~\eqref{eq:two-word},
\[
 w=\ad_{a_1}\cdots\ad_{a_m}[y,\ad_{b_1}\cdots\ad_{b_q}z].
\]
By~\eqref{eq:bracket}, its symbol is the product of
$P_{a_1}\cdots P_{a_m}P_{b_1}\cdots P_{b_q}$ and $m+q+1$ linear factors.
Up to the addition of linear forms in the variables $t_u$ with $u\in I$,
these factors, read from the outside in, are
\[
 \underbrace{\tau,\ldots,\tau}_{m},
 \quad 2t_z-\tau,\quad
 \underbrace{t_z,\ldots,t_z}_{q}.
\]
Indeed, each outside adjoint acts on a word containing both $y$
and $z$, while each middle adjoint acts on a word containing only
$z$ of the two. The bracket with $y$ contributes $t_z-t_y=2t_z-\tau$
plus the sum of the variables corresponding to the letters occurring
in the middle factors.

It follows that $P_w$ has degree at most $q+1$ in $t_z$. To attain
this degree we must take $t_z$ at each middle position and $2t_z$
at $y$. The remaining $m$ factors have degree one in~$\tau$,
so
\[
 [\tau^m t_z^{q+1}]P_w
       =2P_{a_1}\cdots P_{a_m}P_{b_1}\cdots P_{b_q}.
\]
The coefficient on the left vanishes on all words of lower
filtration degree. Indeed, words with fewer than $q$ middle factors
have degree at most $q$ in $t_z$, irrespective of how many outside
factors they have. For words with $q$ middle factors and fewer than
$m$ outside factors, the coefficient of $t_z^{q+1}$ has degree less
than $m$ in $\tau$.

For $q\geq2$, the composite of the surjection of
Lemma~\ref{lem:middle} 
with taking the coefficient of $\tau^m t_z^{q+1}$ is therefore
twice the symbol map~\eqref{eq:ev} on $\Sint^{q+m}(L(X))[I]$.
It is injective by the hypothesis of Proposition~\ref{prop:reduction}, since $q+m\geq2$.
Hence the surjection of Lemma~\ref{lem:middle} is an isomorphism
and taking this coefficient is injective on the component of
degree $(q,m)$ of the associated graded space.

\begin{lemma}\label{lem:middle-criterion}
Assume that Theorem~\ref{th:products} holds for a finite set $I$, and let $f$
be a multilinear Lie polynomial on $I\sqcup\{y,z\}$. 
After the substitution $t_y=\tau-t_z$, the symbol $P_f$ has
degree at most two in $t_z$ (including the case $P_f=0$)
if and only if, modulo $J_5$, $f$ is a linear combination of
words of the form~\eqref{eq:two-word} with at most one middle factor.
If $f$ is alternating in $y,z$, we may lower the degree bound
to one. In this case the two conditions hold if and only if
$f$ factors through $[y,z]$ modulo $J_5$.
\end{lemma}

\begin{proof}
For a word $w$ of the form~\eqref{eq:two-word} with $q\leq1$,
the degree of $P_w$ in $t_z$ is at most $q+1\leq2$.
Conversely, suppose that $P_f$ has degree at most two in $t_z$.
We may assume that $f\notin J_5$. Choose the least pair $(q,m)$
for which $f$ can be represented modulo $J_5$ by a sum of words
of degree at most $(q,m)$. The image of $f$ in the corresponding
component of the associated graded space is nonzero. If $q\geq2$,
the injectivity just proved gives $[\tau^m t_z^{q+1}]P_f\ne0$,
a contradiction. Thus $q\leq1$.

Suppose now that $f$ is alternating in $y,z$. Interchanging $y$
and $z$ sends $t_z$ to $\tau-t_z$, so $P_f$ is odd in
$t_z-\tfrac12\tau$. Thus the two degree bounds are equivalent.
If they hold, let us alternate a representative with at most one
middle factor in each word. Since
\[
 [y,z]-[z,y]=2[y,z],\qquad
 [y,[b,z]]-[z,[b,y]]=[b,[y,z]],
\]
the result factors through $[y,z]$ and is congruent to $2f$
modulo $J_5$. Conversely, as we saw at the beginning of
Section~\ref{sec:two}, substituting $[y,z]$ for $a$ gives a
symbol of degree at most one in $t_z$.
\end{proof}

\begin{proof}[Proof of Proposition~\ref{prop:reduction}]
Let $g$ be a multilinear Lie identity of $W_1$ on $I\sqcup\{y,z\}$.
Then $g-(y\,z)g$ is alternating in $y,z$ and has zero symbol.
By Lemma~\ref{lem:middle-criterion},
\[
 g-(y\,z)g\equiv h|_{a=[y,z]}\pmod{J_5}
\]
for a multilinear Lie polynomial $h$ on $I\sqcup\{a\}$. Every
polynomial vector field is a bracket, since
$[\partial_x,f\partial_x]=f'\partial_x$ and every polynomial
has a polynomial antiderivative. It follows that $h$ itself is
an identity. Relabelling the variables gives the same conclusion
for every transposition, which suffices by the reduction at the
beginning of this section.
\end{proof}

\section{The identity theorems and their consequences}\label{sec:proofs}

\subsection{The integrability algebra and Lie identities}\label{sec:lie-proof}

\begin{proof}[Proof of Theorem~\ref{th:products}]
Suppose that the theorem fails, and let $n$ be the smallest number
of variables for which this happens. A multilinear product of $p\geq2$ factors requires
at least $p$ variables. For $n=p$ the product of the variables spans
the source of~\eqref{eq:ev} and has symbol $1$. Thus $n\geq3$.
By minimality the theorem holds in $n-1$ variables.
Corollary~\ref{cor:one} therefore gives a new Lie identity in $n-1$
variables. But the theorem also holds in $n-3$ variables, so
Proposition~\ref{prop:reduction} excludes precisely such an identity.
\end{proof}

\begin{corollary}\label{cor:filtrations}
The surjections of Lemmas~\ref{lem:productsgr} and~\ref{lem:middle}
are isomorphisms whenever the symmetric degree of the source
is at least two. In the remaining case $p=2$, $s=0$ of
Lemma~\ref{lem:productsgr}, the kernel of~\eqref{eq:productsgr}
is precisely the space of multilinear Lie identities of $W_1$
on $I$.
\end{corollary}

\begin{proof}
For the surjections of Lemmas~\ref{lem:productsgr}
and~\ref{lem:middle}, taking the coefficients of $t_e^s$ and
$\tau^m t_z^{q+1}$, respectively, recovers the symbol
map~\eqref{eq:ev} and twice that map. Thus the first assertion follows from
Theorem~\ref{th:products}.

For $p=2$ and $s=0$, the map~\eqref{eq:productsgr} sends $g$ to
$e\cdot g$. Since $P_{e\cdot g}=P_g$, the second assertion follows
from Theorem~\ref{th:products} applied to two factors on
$I\sqcup\{e\}$.
\end{proof}

\begin{proof}[Proof of the Lie identity assertion of Theorem~\ref{th:main}]
By Theorem~\ref{th:products} and Proposition~\ref{prop:reduction},
there are no new multilinear Lie identities of $W_1$ in any
arity $n\geq2$.
There are no nonzero Lie identities in one variable. Since $J_5$ is
stable under bracket substitutions, induction on $n$ shows that
every multilinear Lie identity belongs to $J_5$. The general case
follows by polarisation.
\end{proof}

\begin{corollary}\label{cor:nilradical}
For the coefficient homomorphism $\Phi$ of
Section~\ref{sec:products}, we have
\[
 \ker\Phi=\sqrt{(0)}=J_5\subset L(X)=\Sint^1(L(X)).
\]
In particular, the nilradical of $\Sint(L(X))$ coincides with
the verbal ideal of Lie identities of $W_1$. Moreover, it annihilates the
augmentation ideal of $\Sint(L(X))$, and the quotient
\[
 \Sint(L(X))/J_5\simeq\Sint(L(X)/J_5)
\]
is an integral domain.
\end{corollary}

\begin{proof}
Recall from Section~\ref{sec:products} that $\Phi$ takes symmetric
degree $p$ to weight $p$, so its kernel is homogeneous.
The homomorphism $\Phi$ is injective on the constants and,
by Theorem~\ref{th:products} and polarisation, in every symmetric
degree $p\geq2$. In degree one, its kernel coincides with the
verbal ideal of Lie identities of $W_1$.

Being a homogeneous ideal concentrated in degree one, the kernel
annihilates the augmentation ideal and, in particular, is square-zero.
Conversely, since the algebra of differential polynomials is an
integral domain, every nilpotent element belongs to the kernel.
Thus the kernel coincides with the nilradical.

By the Lie identity assertion of Theorem~\ref{th:main}, this verbal
ideal is precisely $J_5$. Since the ideal of $\Sint(L(X))$ generated
by $J_5$ is $J_5$ itself, the quotient is naturally isomorphic to
$\Sint(L(X)/J_5)$. It is an integral domain since it embeds in the
algebra of differential polynomials.
\end{proof}

Choosing a vector space complement to $J_5$ in $L(X)$, we obtain
a noncanonical decomposition of graded vector spaces
\[
 \Sint(L(X))\simeq\Sint(L(X)/J_5)\oplus J_5,
\]
in which the second summand is concentrated in symmetric degree
one. Indeed, the chosen complement together with all homogeneous
components of degrees different from one forms a graded subalgebra
mapping isomorphically onto the reduced quotient.

Geometrically, the nonreduced structure of the affine scheme $\operatorname{Spec}\Sint(L(X))$ is supported at the vertex of the corresponding cone, and disappears upon passing to the projective spectrum.

\subsection{The PBW filtration and weak identities}\label{sec:weak-proof}
We now return to the filtration of $A_1$ by the order of
differential operators. As we observed in the introduction,
the corresponding associated graded algebra is commutative.
In degree $p$ of this algebra, the class of a composition of
$p$ vector fields $f_1\partial_x,\ldots,f_p\partial_x$ is
represented by $f_1\cdots f_p\partial_x^p$. We shall use
this observation to reduce the weak identity assertion of
Theorem~\ref{th:main} to its Lie identity assertion.

We denote by $L_{W_1}(X)$ the quotient of $L(X)$ by all Lie identities
of $W_1$, and by $A_{W_1}(X)$ the quotient of $A(X)$ by all weak
identities of $(A_1,W_1)$. Since we consider only the standard embedding
of $W_1$ into $A_1$, we shall use the simplified notation $A_{W_1}(X)$
in place of the more cumbersome $A_{(A_1,W_1)}(X)$. Thus $L_{W_1}(X)$
and $A_{W_1}(X)$ may be regarded as the algebras of operations on vector
fields defined by Lie and associative polynomials, respectively.

Since the coefficient of every Lie identity of $W_1$ vanishes as a
differential polynomial, for $I=\{x_1,\ldots,x_n\}$ the
map~\eqref{eq:ev} admits the factorisation
\begin{equation}\label{eq:images}
 \Sint^p(L(X))[n]\twoheadrightarrow\Sint^p(L_{W_1}(X))[n]
                \longrightarrow\k[t_1,\ldots,t_n]_{n-p}.
\end{equation}
By Corollary~\ref{cor:nilradical}, the second arrow is injective.
In symmetric degree one, the kernel of the first arrow consists
precisely of the multilinear Lie identities of $W_1$. In every
higher symmetric degree, the first arrow is an isomorphism.
Consequently, in every positive degree we may identify
$\Sint^p(L_{W_1}(X))[n]$ with the space of symbols of products of $p$
coefficients of Lie words.

Consider now the Poincar\'e--Birkhoff--Witt filtration of $A(X)=U(L(X))$.
Its $p$th term $A^{\leq p}(X)=U^{\leq p}(L(X))$ is spanned by
products of at most $p$ elements of $L(X)$, including the empty
product. We use the induced filtration on quotients of $A(X)$,
writing $A_{W_1}^{\leq p}(X)$ for the image of $A^{\leq p}(X)$
in $A_{W_1}(X)$.
The analogy between these two filtrations is particularly apparent from the formulas
\[
  \partial_x f=f\partial_x+f'
       \quad(f\in\k[x]),\qquad
  ab=ba+[a,b]
       \quad(a,b\in L(X)).
\]
In the first case, a differentiation falls on the coefficient, lowering the order by one.
In the second, two Lie factors are replaced by their bracket.

By the order of a nonzero element
in $A_{W_1}(X)$ we mean the largest order attained by its values on polynomial vector fields.
Since Lie polynomials in vector fields are again vector
fields, the order of an operation in $A_{W_1}(X)$ cannot
exceed the PBW degree. The following proposition shows that equality
always holds. 
Its first assertion, together with the Lie identity assertion of Theorem~\ref{th:main}, reduces the proof of the weak
identity assertion to a single calculation.

\begin{proposition}\label{prop:pbw}
Modulo $J_3^w$, every weak identity of $(A_1,W_1)$ is congruent to a Lie
identity of~$W_1$. 
On $A_{W_1}(X)$ the PBW filtration coincides with the filtration
by order. 
For a class in $\gr_p A_{W_1}(X)[n]$, choose a representative $v\in A^{\le p}(X)[n]$. Evaluate $v$ on the generic vector
fields $x_iD$ and take the coefficient of~$D^p$. Via the identification in \eqref{eq:images}, the symbol of this coefficient
gives an isomorphism
\begin{equation}\label{eq:pbw}
             \gr_pA_{W_1}(X)[n]\simeq\Sint^p(L_{W_1}(X))[n]
                  \qquad(1\leq p\leq n).
\end{equation}
\end{proposition}

\begin{proof}
For any $p\geq 0$ and any $v\in A^{\leq p}(X)$, the coefficient
of $D^p$ obtained in this way depends only on the image of $v$
in $A_{W_1}^{\leq p}(X)$. 
Indeed, for a weak identity of $(A_1,W_1)$ this coefficient
vanishes under every polynomial specialisation and hence is zero,
since arbitrary finite jets at the origin can be realised by
polynomial inputs. For $p\geq1$ the coefficient of $D^p$ vanishes
on $A_{W_1}^{\leq p-1}(X)$. By the Leibniz rule, if two differential operators have orders at most $p$ and $q$, 
respectively, the coefficient
of $D^{p+q}$ in their product is the product of their respective coefficients of $D^p$ and $D^q$. Thus taking the
coefficient of $D^p$ in each degree $p$ defines the last arrow in the following sequence of graded algebra
homomorphisms
\[
 \Sint(L(X))\twoheadrightarrow
 \gr(A(X)/J_3^w)\twoheadrightarrow\gr A_{W_1}(X)
 \xrightarrow{\ \sigma\ }\k[u^{(j)}\mid u\in X,\ j\geq0].
\]
The first arrow is induced by the PBW isomorphism
$S(L(X))\simeq\gr A(X)$, since the class of
$\stw(a,b,c)\in J_3^w$ in $\gr_2 A(X)$ is $\rho(a,b,c)$.
The second arrow is induced by the quotient map
$A(X)/J_3^w\twoheadrightarrow A_{W_1}(X)$, since every element
of $J_3^w$ is a weak identity of $(A_1,W_1)$. Denote the
composite of the two surjections by $\theta$.

The coefficient of $D^p$ in a composition of $p$ vector fields
is the product of their coefficients. Hence
\[
 \sigma\circ\theta=\Phi.
\]
Consequently, $\ker\theta\subseteq\ker\Phi$. Conversely, by
Corollary~\ref{cor:nilradical}, the kernel of $\Phi$ consists
of Lie identities of $W_1$, which already vanish in $A_{W_1}(X)$.
Thus $\ker\theta=\ker\Phi$ and, since $\theta$ is surjective,
$\sigma$ is injective.

Since $\ker\Phi$ is concentrated in degree one, both surjections
are isomorphisms in degrees $p\geq2$. If a weak identity of
$(A_1,W_1)$ had PBW degree $p\geq2$ modulo $J_3^w$, its highest
PBW class would be a nonzero element of the kernel of the second
surjection. Thus every weak identity is represented modulo $J_3^w$
by a constant plus a Lie polynomial. Evaluating at zero shows
that the constant is zero, and the Lie polynomial is necessarily
an identity of $W_1$.

The injectivity of $\sigma$ shows that every nonzero operation
of PBW degree $p$ attains order $p$ on polynomial inputs.
Moreover, by Corollary~\ref{cor:nilradical}, $\theta$ induces
an isomorphism of graded algebras
\[
 \Sint(L_{W_1}(X))\xrightarrow{\ \sim\ }\gr A_{W_1}(X)
\]
sending a product of Lie operations to the PBW class of their
associative product. On passing to multilinear symbols, its
inverse is precisely~\eqref{eq:pbw}, by~\eqref{eq:images}.
\end{proof}

\begin{proof}[Proof of the weak identity assertion of Theorem~\ref{th:main}]
By Proposition~\ref{prop:pbw} and the Lie identity assertion,
it suffices to show that $J_5\subset J_3^w$. Since $J_3^w\cap L(X)$ is
a verbal ideal, we need only check that $\stLie$, viewed as an
associative polynomial, belongs to $J_3^w$.

Let $a_1,\ldots,a_4,b$ be free generators, and let $K\subseteq J_3^w$
be the ordinary two-sided ideal generated by the values of $\stw$
on triples of free generators. Expanding the paired adjoints
in~\eqref{eq:pairings} gives
\[
 \stLie(a_1,a_2,a_3,a_4;b)=\Alt_{1,2,3,4}
 \bigl(a_1a_2a_3a_4b+ba_1a_2a_3a_4-2a_1a_2ba_3a_4\bigr).
\]
Indeed, for each pairing, writing $u,v$ for the two brackets,
we have
\[
 [u,[v,b]]+[v,[u,b]]=(uv+vu)b+b(uv+vu)-2(ubv+vbu).
\]
Whenever three of the alternating letters are consecutive,
the alternating sum belongs to $K$. Indeed, grouping the
permutations according to the remaining letter gives four
sums, each containing a value of $\stw$ on the three consecutive
letters as a factor. Consequently,
\[
 \stLie(a_1,a_2,a_3,a_4;b)
 \equiv -2\Alt_{1,2,3,4}a_1a_2ba_3a_4\equiv -\Alt_{1,2,3,4}a_1\stw(a_2,b,a_3)a_4\equiv 0\pmod K.
\]
Indeed, the two terms of $\stw(a_2,b,a_3)$ in which $b$ is in the
middle contribute equally, and the other four vanish by the
preceding observation. Thus the calculation works over $\mathbb Z$.
\end{proof}

The images in $\gr_2 A(X)\simeq S^2(L(X))$ of the generators $\stw(a,b,c)$ of $J_3^w$, with $a,b,c\in L(X)$, are precisely the defining
relations $\rho(a,b,c)$ of $\Sint(L(X))$. It turns out that the ideal they generate differs from $\gr J_3^w$ only in
degree one.

\begin{corollary}\label{cor:pbw-radical}
In $S(L(X))$ we have
\[
 \gr J_3^w=\ker(\Phi\circ\pi)
          =\sqrt{\Iint(L(X))}
          =\Iint(L(X))\oplus J_5,
\]
where the direct sum is one of graded vector spaces.
\end{corollary}

\begin{proof}
By Theorem~\ref{th:main}, the kernel of
\[
 S(L(X))\longrightarrow\gr A_{W_1}(X)
\]
is $\gr J_3^w$. Composing this map with the injection $\sigma$
constructed in the proof of Proposition~\ref{prop:pbw} gives
$\Phi\circ\pi$. Thus $\gr J_3^w$ is the inverse image under $\pi$
of the nilradical of $\Sint(L(X))$, by Corollary~\ref{cor:nilradical}.
Since $\ker\pi=\Iint(L(X))$, this inverse image is
$\sqrt{\Iint(L(X))}$. The last equality follows since $\pi$ is
an isomorphism in symmetric degree one.
\end{proof}

\subsection{Subalgebras of codimension one}\label{sec:intersections}

It follows from the interpretation of the integrability condition
in Section~\ref{sec:integrability} that, for every Lie subalgebra
$\mathfrak h$ of codimension one in a Lie algebra $\frg$, we have
\[
  \rho(a,b,c)\in\mathfrak h S(\frg)\qquad(a,b,c\in\frg).
\]
Does the corresponding assertion hold in the universal enveloping
algebra?

The PBW symmetrisation map need not send $\mathfrak h S(\frg)$
into $\mathfrak h U(\frg)$. Indeed, for $a\in\frg$ and
$b\in\mathfrak h$ we have
\[
  \frac12(ab+ba)\equiv\frac12[a,b]\pmod{\mathfrak h U(\frg)}.
\]
We shall see that the images $\stw(a,b,c)$ of the integrability
relations $\rho(a,b,c)$ do belong to this right ideal.

\begin{lemma}\label{lem:right-ideal}
Let $\mathfrak h$ be a Lie subalgebra of codimension one in a Lie
algebra $\frg$. The right ideal $\mathfrak h U(\frg)$ contains the
two-sided ideal generated by all $\stw(a,b,c)$ with $a,b,c\in\frg$.
\end{lemma}

\begin{proof}
The adjoint action of $\frg$ on $U(\frg)$ is by
derivations, so it preserves the linear span of the values of
$\stw$ on $\frg$. Thus the right ideal generated by these values
is already two-sided. Since $\stw$ is alternating and $\mathfrak h$
has codimension one, it suffices to consider $\stw(a,b,c)$ with
$b,c\in\mathfrak h$. In this case
\[
  \stw(a,b,c)=a[b,c]+b[c,a]+c[a,b]
  \equiv a[b,c]\equiv [a,[b,c]]\pmod{\mathfrak h U(\frg)}.
\]
Under the adjoint action of $\mathfrak h$ on the one-dimensional
space $\frg/\mathfrak h$, the commutator $[b,c]$ acts trivially.
Hence $[a,[b,c]]\in\mathfrak h$.
\end{proof}

\begin{theorem}\label{th:intersections}
Let $\mathfrak h$ range over all Lie subalgebras of codimension one
in $L(X)$. Then
\[
  J_5=\bigcap_{\mathfrak h}\mathfrak h,\qquad
  J_3^w=\bigcap_{\mathfrak h}\mathfrak h A(X),\qquad
  \gr J_3^w=\bigcap_{\mathfrak h}\mathfrak h S(L(X))=\sqrt{\Iint(L(X))}.
\]
\end{theorem}

\begin{proof}
By Lemma~\ref{lem:right-ideal}, we have
\[
  J_3^w\subseteq\bigcap_{\mathfrak h}\mathfrak h A(X).
\]
Choose an ordered basis of $L(X)$ by appending one element to
a basis of $\mathfrak h$. Since $\mathfrak h$ is a Lie subalgebra,
the PBW monomials containing at least one basis element of
$\mathfrak h$ form a basis of $\mathfrak h A(X)$. Thus
$\gr(\mathfrak h A(X))=\mathfrak h S(L(X))$.
We claim that
\[
  \gr J_3^w
  \subseteq\gr\Bigl(\bigcap_{\mathfrak h}\mathfrak h A(X)\Bigr)
  \subseteq\bigcap_{\mathfrak h}\mathfrak h S(L(X))
  \subseteq\ker(\Phi\circ\pi)=\gr J_3^w.
\]
The second inclusion holds for any family of filtered subspaces
with the induced filtrations. The final equality is
Corollary~\ref{cor:pbw-radical}. It remains to prove the last
inclusion.

Suppose that $v\in S(L(X))$ satisfies $(\Phi\circ\pi)(v)\ne0$.
Since $\k$ is infinite and polynomial inputs realise arbitrary
finite jets at the origin, we can choose a substitution
$\psi\colon L(X)\to W_1$ for which this differential polynomial
takes a nonzero value at the origin. Sending an unused generator
to $\partial_x$, we may assume that
\[
  \mathfrak h=\psi^{-1}(x\k[x]\partial_x)
\]
has codimension one in $L(X)$. The homomorphism $S(L(X))\to\k$
sending each Lie polynomial $a$ to the value at the origin of
the coefficient of $\psi(a)$ annihilates $\mathfrak h S(L(X))$
and takes $v$ to the chosen nonzero value. This proves the claim.

All inclusions are therefore equalities. Equality in the first
inclusion gives
\[
  J_3^w=\bigcap_{\mathfrak h}\mathfrak h A(X)
\]
by induction on the PBW degree. Indeed, from any nonzero element
of the intersection we may subtract an element of $J_3^w$ with
the same highest PBW class, lowering the PBW degree.
Taking symmetric degree one in the third assertion gives the
first assertion by Corollary~\ref{cor:pbw-radical}.
\end{proof}

In particular, taking the associated graded commutes with this
intersection of right ideals. Intersecting the subalgebras before
forming the right ideal gives the strict inclusion
\[
  \Bigl(\bigcap_{\mathfrak h}\mathfrak h\Bigr)A(X)
  =J_5 A(X)\subsetneq J_3^w
  =\bigcap_{\mathfrak h}\mathfrak h A(X).
\]
Indeed, in the usual grading by word length the left-hand side has no
nonzero elements of degree less than five, whereas the right-hand
side contains $\stw(x_1,x_2,x_3)$.

The intersection of the left ideals $A(X)\mathfrak h$ is also
$J_3^w$. Indeed, the antipode of $U(L(X))$ interchanges the left
and right ideals generated by each $\mathfrak h$ and fixes every
$\stw(a,b,c)$ with $a,b,c\in L(X)$, since reversing the order of
the three factors cancels the sign from negating them.

\begin{remark}\label{rem:simultaneous-evaluation}
Let $V$ be a finite-dimensional subspace of $\Sint(L_{W_1}(X))$.
There exists a single evaluation
\[
  \varphi\colon L_{W_1}(X)\longrightarrow W_1
\]
such that $\Sint(\varphi)$ is injective on $V$.

By Corollary~\ref{cor:nilradical}, we may regard $V$ as a space
of polynomials in finitely many jet variables. Since $\k$ is
infinite, evaluations at tuples of scalars span $V^*$. Choose
$\dim V$ such tuples whose evaluations form a basis, and prescribe
the corresponding jets at distinct points of the affine line.
Polynomial interpolation with multiplicities realises all these
prescriptions simultaneously, separately for each generator.

Let $\varphi$ be the resulting evaluation. Compose $\Sint(\varphi)$
with the homomorphism
\[
  \Sint(W_1)\longrightarrow\k[a],\qquad f(x)\partial_x\longmapsto f(a),
\]
obtained by setting $c=1$ in Remark~\ref{rem:intW1}. Evaluating
at the chosen points recovers the basis of $V^*$, proving
injectivity on $V$. In particular, the maps $\Sint(\varphi)$
separate the elements of $\Sint(L_{W_1}(X))$.
\end{remark}

\subsection{Commutator Lie algebras} 
Let us now spell out the consequence of Theorem~\ref{th:main}
mentioned in the introduction.

\begin{corollary}\label{cor:commutators}
All Lie identities common to the commutator Lie algebras of Novikov
algebras follow from $\stLie$. The same holds for anti-pre-Lie algebras.
\end{corollary}

\begin{proof}
All commutator Lie algebras in the two classes satisfy $\stLie$
by~\cite[Prop.~2.7 and Th.~2.8]{BDLW}, respectively. Moreover, both
classes contain $W_1$. Indeed, identifying $f\partial_x$ with $f$, we
recover its Lie bracket as the commutator of the Novikov product
$(f,g)\mapsto fg'$ and also of the anti-pre-Lie product
$(f,g)\mapsto -fg'-2f'g$, see~\cite[Ex.~3.29]{BL22}
and~\cite[Prop.~2.3]{BDLW}. Thus every Lie identity common to either
class holds in $W_1$ and hence follows from $\stLie$ by
Theorem~\ref{th:main}.
\end{proof}

\section{Molev's cocharacter formulas}\label{sec:molev}

The Lie cocharacters of $W_1$ and the weak cocharacters of
$(A_1,W_1)$ are the characters of the $\sS_n$-modules $L_{W_1}(X)[n]$
and $A_{W_1}(X)[n]$, respectively. Molev~\cite[Th.~1 and~2]{Mol}
computed both characters for smooth vector fields on the real line.
He proved the first formula in full and indicated how to adapt the
proof to the second.

Since polynomials realise arbitrary finite jets
at a point, smooth and polynomial vector fields on the real line
satisfy the same Lie identities and, when regarded as differential
operators, the same weak identities. Comparing coefficients of
differential monomials gives, in each
arity, systems of linear equations with integer coefficients.
Thus the $\sS_n$-modules $L_{W_1}(X)[n]$ and $A_{W_1}(X)[n]$
over $\mathbb R$ and over $\k$ are obtained by extension
of scalars from the same two $\mathbb Q\sS_n$-modules.
In particular, their characters are independent of the ground field.

We shall use the coinvariant algebra $\calH_n$ of $\sS_n$ in place of the
isomorphic graded $\sS_n$-module of harmonic polynomials used by
Molev, and denote by $\calH_n^j$ the homogeneous part of degree $j$. Since in characteristic zero the first $n$ power sums freely
generate the algebra of symmetric polynomials, we may write
\[
 \calH_n=\k[t_1,\ldots,t_n]/(p_1,\ldots,p_n),
 \qquad p_j=\sum_{i=1}^n t_i^j.
\]
\begin{theorem}\label{th:cocharacter}
For $1\leq p\leq n$ we have an isomorphism of $\sS_n$-modules
$\Sint^p(L_{W_1}(X))[n]\simeq\calH_n^{n-p}$.
\end{theorem}

Combining Theorem~\ref{th:cocharacter} with
Proposition~\ref{prop:pbw}, we obtain
\[
 \gr_pA_{W_1}(X)[n]\simeq\calH_n^{n-p}
 \qquad(1\leq p\leq n).
\]
This refines Molev's formula for the weak cocharacters
by identifying the homogeneous components of the coinvariant
algebra in degrees $0,\ldots,n-1$ with the successive quotients
of the PBW filtration, or, equivalently, of the filtration
by the order of differential operators. 

Since $\Sint^1(L_{W_1}(X))=L_{W_1}(X)$, the case $p=1$ of
Theorem~\ref{th:cocharacter} gives Molev's formula for the Lie
cocharacters. For the weak cocharacters, we use semisimplicity
of $\sS_n$-modules to split the PBW filtration. We thus recover
both of Molev's formulas
\[
 L_{W_1}(X)[n]\simeq\calH_n^{n-1},\qquad
 A_{W_1}(X)[n]\simeq\bigoplus_{d=0}^{n-1}\calH_n^d.
\]

\subsection{Restriction and descent}
By the second arrow of~\eqref{eq:images}, we may regard
$\Sint^p(L_{W_1}(X))[n]$ as a subspace of
$\k[t_1,\ldots,t_n]_{n-p}$. We shall prove that, for each fixed
differential degree $d$, the projection to the
coinvariant algebra
\begin{equation}\label{eq:projection}
             \Sint^{n-d}(L_{W_1}(X))[n]\longrightarrow\calH_n^d
\end{equation}
is an isomorphism for all sufficiently large $n$. Let us first
explain why this suffices. The key observation is that the two
families of representations in Theorem~\ref{th:cocharacter}
satisfy the same restriction rule.

\begin{lemma}\label{lem:restriction}
For $1\leq p\leq n$ we have
\begin{align}
 \Res_{\sS_n}^{\sS_{n+1}}\Sint^{p+1}(L_{W_1}(X))[n+1]
       &\simeq\bigoplus_{r=p}^n\Sint^r(L_{W_1}(X))[n],
       \label{eq:res-products}\\
 \Res_{\sS_n}^{\sS_{n+1}}\calH_{n+1}^{n-p}
       &\simeq\bigoplus_{r=p}^n\calH_n^{n-r}.
       \label{eq:res-harmonics}
\end{align}
\end{lemma}

\begin{proof}
To prove the first statement, we distinguish the variable
$e=x_{n+1}$ in a product of $p+1$ Lie words. Since $p+1\geq2$,
the first arrow of~\eqref{eq:images} is an isomorphism in
symmetric degree $p+1$, so we may use the filtration of
Section~\ref{sec:one}. Applying Lemma~\ref{lem:productsgr}
with $p+1$ in place of $p$, we obtain, for $0\leq s\leq n-p$,
a surjection
\[
  \Sint^{p+s}(L(X))[n]\twoheadrightarrow F_s[n+1]/F_{s-1}[n+1].
\]
By Corollary~\ref{cor:filtrations}, this map is an isomorphism
for $p+s\geq2$. For $p=1$ and $s=0$, its kernel consists precisely
of the multilinear Lie identities of $W_1$ in $x_1,\ldots,x_n$.
Thus, by~\eqref{eq:images}, taking the
coefficient of $t_e^s$ in the symbol identifies
$F_s[n+1]/F_{s-1}[n+1]$ with $\Sint^{p+s}(L_{W_1}(X))[n]$.
There are only $n-p$ brackets, so $F_{n-p}[n+1]$ is the whole space.
The filtration is $\sS_n$-invariant, and semisimplicity
gives~\eqref{eq:res-products} with $r=p+s$.

For the second statement, we recall that by Chevalley's theorem~\cite{Che}, the polynomial algebra is free
over its subalgebra of symmetric polynomials. Choosing an equivariant
graded section of the quotient map onto $\calH_n$, we obtain by
multiplication an isomorphism of graded modules over the symmetric
polynomials
\[
      \k[t_1,\ldots,t_n]\simeq\calH_n\otimes\k[p_1,\ldots,p_n].
\]
Adjoin $t_{n+1}$ and impose the first $n$ power sum relations for
$n+1$ variables. In the second factor this simply sets
$p_j=-t_{n+1}^j$ for $1\leq j\leq n$, leaving
$\calH_n\otimes\k[t_{n+1}]$. The last relation has degree $n+1$,
so taking the component of degree $n-p$ gives~\eqref{eq:res-harmonics}.
\end{proof}

We may now argue by induction on $d=n-p$ and, for each $d$, by
descending induction on $n$. For $d=0$ both modules are trivial
of dimension one. For each fixed $d>0$, the
isomorphism~\eqref{eq:projection} for all sufficiently large $n$,
which we shall establish in Section~\ref{sec:projection}, provides
the starting point for the descending induction. Suppose that the
assertion of Theorem~\ref{th:cocharacter} is known for $n+1$
variables and $p+1$ factors, so that the differential degree is still
$d$. Restriction gives an isomorphism between the two direct sums
of Lemma~\ref{lem:restriction}. For $r>p$ we have $n-r<d$, so the
corresponding summands are isomorphic by induction on $d$.
Cancelling them proves the assertion for $n$ variables and $p$ factors.

Observe that it is the isomorphism of representations which descends
in this argument. We make no assertion about the map~\eqref{eq:projection}
in small arities.

\subsection{An affine chart and specialisation of a repeated variable}\label{sec:chart}

We now return to \eqref{eq:projection}, keeping $d$ fixed and taking $n$ sufficiently large. Since every monomial of degree $d$
involves at most $d$ variables, it will suffice, as we shall verify at the end of Section~\ref{sec:projection}, to consider invariants under permutations of the last $n-d$ variables. On the side of products of coefficients, polarisation allows us to replace these variables by a single repeated variable $e$, leaving $d$ other variables. We shall see that the resulting operation is determined by its values at $e=\partial_x$.

Let $L_{W_1}^{(d+1)}$ be the relatively free Lie algebra on $e,y_1,\ldots,y_d$
in the variety generated by $W_1$. In terms of the differential
polynomials of Section~\ref{sec:symbols}, specialising $e$ to
$\partial_x$ amounts to setting $e=1$ and $e^{(j)}=0$ for $j>0$.
Since this specialisation sends $e$ to $1$, the resulting
coefficient homomorphism factors through the coordinate algebra
of the affine chart discussed in Section~\ref{sec:integrability}.

As we saw in Section \ref{sec:standard}, the operator $\ad_e$ extends to a derivation of $\Sint(L_{W_1}^{(d+1)})$; it 
annihilates $e-1$, and therefore descends to the coordinate algebra $\Sint(L_{W_1}^{(d+1)})/(e-1)$ of our affine chart, where
$\ad_e\alpha_e(a)=\alpha_e([e,a])$.
The integrability condition~\eqref{eq:integrability} for the triple
$e,a,b$ now reads
\begin{equation}\label{eq:chart}
 \alpha_e([a,b])=\alpha_e(a)\ad_e\alpha_e(b)-\alpha_e(b)\ad_e\alpha_e(a).
\end{equation}

\begin{proposition}\label{prop:chart}The algebra $\Sint(L_{W_1}^{(d+1)})/(e-1)$
with the derivation $\ad_e$ is the free unital commutative
differential algebra on $\alpha_e(y_1),\ldots,\alpha_e(y_d)$.
Moreover, the quotient map is injective on each component of fixed symmetric 
degree of $\Sint(L_{W_1}^{(d+1)})$.
\end{proposition}

\begin{proof}
By Corollary~\ref{cor:nilradical}, substituting $uD$ for each
generator $u$ and taking products of coefficients embeds
$\Sint(L_{W_1}^{(d+1)})$ in the algebra of differential polynomials
in $e,y_1,\ldots,y_d$. Indeed, setting the remaining generators
equal to zero gives a retraction from the countably generated case.

In particular, $\Sint(L_{W_1}^{(d+1)})$ is a domain. If $v\ne0$ has lowest
and highest homogeneous components $v_i$ and $v_j$, the lowest
and highest components of $(e-1)v$ are $-v_i$ and $ev_j$, of
degrees $i$ and $j+1$. Thus the ideal $(e-1)$ contains no nonzero
homogeneous elements.

Since $\alpha_e(e)=1$, induction on Lie words using~\eqref{eq:chart}
shows that the elements $\alpha_e(y_i)$ generate the quotient
as a differential algebra. Hence there is a surjection
\[
 \k[y_i^{(j)}\mid 1\leq i\leq d,\ j\geq0]
       \longrightarrow \Sint(L_{W_1}^{(d+1)})/(e-1),\qquad
 y_i^{(j)}\longmapsto\alpha_e(\ad_e^j y_i).
\]
To obtain the inverse, compose the embedding at the beginning
of the proof with the specialisation $e=1$, $e^{(j)}=0$ for
$j>0$. The composite factors through the quotient by $e-1$. 
The induced map sends $\alpha_e(\ad_e^j y_i)$ to $y_i^{(j)}$, since
$\ad_D^j(y_iD)=y_i^{(j)}D$.
\end{proof}

\begin{remark}
For $d\geq1$, injectivity in symmetric degree one identifies
$L_{W_1}^{(d+1)}$, via $a\mapsto\alpha_e(a)D$, with the Lie
algebra generated by the derivations $D,y_1D,\ldots,y_dD$.
By Theorem~\ref{th:main}, all Lie relations among these derivations follow from $\stLie$. This proves 
the conjecture of Kirillov, Ovsienko and Udalova in its original
form~\cite{KOU}, see also~\cite[Cor.~5.1]{HC26}.

More generally, an element of $A_{W_1}(X)$ of PBW degree $p$
attains order $p$ even if we prescribe the value $\partial_x$
for any one generator $e$. 
Indeed, apply the inverse of the graded isomorphism constructed in the proof of Proposition~
\ref{prop:pbw} to its highest PBW class. The restriction of the resulting element of $\Sint^p(L_{W_1}(X))$ 
to the chart $e=1$ is the
coefficient of $D^p$ obtained by setting $e = 1$ and $e^{(j)}=0$ for $j > 0$ and keeping the remaining inputs
generic.
This restriction is nonzero by injectivity in symmetric degree $p$,
and polynomial inputs realise arbitrary finite jets.

In the proof of Theorem~\ref{th:intersections} it suffices to check the last inclusion on elements homogeneous in symmetric
degree, since both $\ker(\Phi\circ\pi)$ and the ideals $\mathfrak h S(L(X))$ are homogeneous. For such an element $v$ outside
$\ker(\Phi\circ\pi)$, the substitution $\psi$ giving a nonzero value at the origin may be chosen to send any one
prescribed generator $e$ to $\partial_x$, even if $e$ occurs in $v$.
Indeed, the nonzero image of $v$ in
$\Sint(L_{W_1}(X))$ remains nonzero upon restriction to the chart
$e=1$ by Proposition~\ref{prop:chart}. Realising the remaining
jets at the origin, we see that all three intersections in
Theorem~\ref{th:intersections} may be taken over the subalgebras
\[
  \mathfrak h=\psi^{-1}(x\k[x]\partial_x),\qquad
  \psi\colon L(X)\longrightarrow W_1,\qquad
  \psi(e)=\partial_x.
\]
In particular, none of these subalgebras contains $e$.

If we allow formal vector fields, every subalgebra of
codimension one in $L(X)$ not containing $e$ arises in
this way. Indeed, the realisation theorem of Guillemin and
Sternberg~\cite{GS}, in the form stated by
Draisma~\cite[Th.~3.3]{Dra}, gives an action with the
prescribed stabiliser at the origin, and the vector field
representing $e$ can be straightened to $\partial_x$ since
it does not vanish there.
\end{remark}

\subsection{Projection to the coinvariant algebra}\label{sec:projection}
Fix $d>0$, write $n=d+a$ with $a\geq d$ and put
\[
              T=(t_1,\ldots,t_d),\qquad
              Z=(t_{d+1},\ldots,t_n).
\]
Let $\sS_a$ permute the last $a$ variables. We shall compare the two
sides of~\eqref{eq:projection} by identifying their $\sS_a$-invariants
with the same space of polynomials in $T$.

On the side of products we claim that
\begin{equation}\label{eq:repeated}
 \bigl(\Sint^a(L_{W_1}(X))[n]\bigr)^{\sS_a}\xrightarrow{\ \sim\ }\k[T]_d,\qquad
                          P\longmapsto P(T,0).
\end{equation}
Indeed, in the operation with symbol $P$, replace each of
$x_{d+1},\ldots,x_n$ by $e$, and call the first $d$ variables
$y_1,\ldots,y_d$. This gives an element of
$\Sint^a(L_{W_1}^{(d+1)})$ of degree $a$ in $e$ and multilinear in the $y_i$.
Polarising in $e$ and dividing by $a!$ recovers the original
operation, since it is symmetric in the last $a$ arguments. Setting $Z=0$ means that the repeated
vector field is~$\partial_x$, since the only terms which survive
are those in which its coefficient is never differentiated. By
Proposition~\ref{prop:chart}, this specialisation determines the
element of $\Sint^a(L_{W_1}^{(d+1)})$. This proves injectivity.

To lift a monomial $T^\gamma$ with $\sum_i\gamma_i=d$, it suffices to
polarise in $e$ the product
\begin{equation}\label{eq:lift}
                  e^{a-d}\prod_{i=1}^d\ad_e^{\gamma_i}y_i
\end{equation}
and divide by $a!$. Indeed, this product has $a$ factors and uses
exactly $a$ copies of $e$, and on our chart it becomes
$\prod_i y_i^{(\gamma_i)}$.

On the side of coinvariants we have
\[
 \k[T,Z]^{\sS_a}=\k[T,p_1(Z),\ldots,p_a(Z)],
\]
where $p_j(Z)$ denotes the $j$th power sum in the indicated
variables. Taking invariants is exact. The ideal of relations
is generated by the power sums $p_j(T)+p_j(Z)$, $1\leq j\leq n$.
Since these generators are $\sS_a$-invariant, we may
express any invariant element of the ideal in terms of them with
invariant coefficients by averaging over $\sS_a$. Thus in degree $d\leq a$ the only
relations to impose are
\begin{equation}\label{eq:elimination}
                  p_j(Z)=-p_j(T)\qquad(1\leq j\leq d).
\end{equation}
Eliminating these power sums identifies $(\calH_n^d)^{\sS_a}$
with $\k[T]_d$.

Under these two identifications, the restriction of
\eqref{eq:projection} to $\sS_a$-invariants becomes an endomorphism
of $\k[T]_d$. Even for $d=1$ this endomorphism is not the identity.
 In this case the
product in~\eqref{eq:lift} is $e^{a-1}\cdot[e,y_1]$.
When we polarise in $e$, each of the letters $x_2,\ldots,x_n$
occurs inside the bracket in exactly $(a-1)!$ of the $a!$
summands. 
Thus the inverse of~\eqref{eq:repeated} sends $t_1$ to
\[
 \frac1a\sum_{j=2}^n(t_1-t_j)=t_1-\frac1a p_1(Z).
\]
Setting $Z=0$ gives back $t_1$, whereas in the coinvariant algebra
we obtain $(1+\frac1a)t_1$.

\begin{proof}[Proof of Theorem~\ref{th:cocharacter}]
Let us now compute, for general $d$, the matrix of this
endomorphism in the monomial basis. 
To lift $T^\gamma$ under~\eqref{eq:repeated}, first give the
$a$ copies of $e$ in~\eqref{eq:lift} distinct labels, and
then average over $\sS_a$.
We may assign the labels $x_{d+1},\ldots,x_{2d}$ in a fixed
order to the $d$ copies of $e$ occurring inside brackets.
The remaining $a-d$ copies contribute only undifferentiated
factors to the coefficient and hence do not affect the symbol.
Thus before averaging we obtain the same polynomial in
$t_1,\ldots,t_{2d}$ as for $a=d$. Its part free of $Z$ is
$T^\gamma$.

A monomial involving $r\geq1$ distinct variables from $Z$, with
positive exponents $b_1,\ldots,b_r$, contributes, apart from its
factor in $T$, the average
\[
 \frac{1}{a(a-1)\cdots(a-r+1)}
 \sum_{\substack{d<i_1,\ldots,i_r\leq n\\
                  i_1,\ldots,i_r\ \text{pairwise distinct}}}
                  t_{i_1}^{b_1}\cdots t_{i_r}^{b_r}.
\]
Indeed, each ordered $r$-tuple of pairwise distinct indices
occurs for exactly $(a-r)!$ of the $a!$ permutations.
By inclusion-exclusion, the numerator is a polynomial in the power
sums of $Z$ with coefficients independent of $a$. Indeed, imposing
equalities among the indices replaces the exponents in each block
of equal indices by their sum and gives a product of power sums.
For instance, for $r=2$ we obtain
$p_{b_1}(Z)p_{b_2}(Z)-p_{b_1+b_2}(Z)$.

Since the exponents $b_j$ are positive and their sum is at most
$d$, only power sums $p_j(Z)$ with $1\leq j\leq d$ occur. Thus
after~\eqref{eq:elimination} the numerator is independent of $a$.
Multiplying the matrix by $a(a-1)\cdots(a-d+1)$, we see that each
term with $r\geq1$ contributes a polynomial in $a$ of degree at
most $d-r$. Consequently, in the column corresponding to $T^\gamma$,
the only contribution to the coefficient of $a^d$ comes from the
part $T^\gamma$ free of $Z$. The resulting polynomial matrix
therefore has degree $d$ and leading coefficient equal to the
identity matrix.
Its determinant is therefore monic, so the original matrix is invertible for all
sufficiently large integers $a$.

It remains to pass from invariants to the whole map. Since every monomial of degree $d$ involves at most $d$
variables, any nonzero kernel would, by $\sS_n$-equivariance,
contain a polynomial $P$ with $P(T,0)\ne0$. Averaging $P$
over $\sS_a$ leaves $P(T,0)$ unchanged and hence gives
a nonzero invariant in the kernel. For surjectivity, the class of every
monomial of degree~$d$ is a translate of the class of a monomial
in $T$. The latter class is $\sS_a$-invariant. Hence surjectivity
on invariants implies surjectivity on the whole space as well.
This proves that~\eqref{eq:projection} is an isomorphism for each
fixed $d$ and all sufficiently large $n$. The descent following
Lemma~\ref{lem:restriction} completes the proof.
\end{proof}

\section*{History of the proof and use of AI}
Each of the last three authors consulted an AI agent. All three agents
suggested using the Koszul complex to study the first syzygies of the
ideals considered by Kirillov, Kontsevich and Molev~\cite{KK,KKM,Mol}.
The agents went on to produce proofs of the conjecture on Lie identities
along these lines. Those proofs were different from the one presented
here. In particular, all of them relied on the results of Molev~\cite{Mol},
which we reprove independently in Section~\ref{sec:molev}.

An auxiliary object in one of those proofs seemed to us particularly unmotivated. Trying to understand why it appeared led us to the
integrability algebra and to the scheme of subalgebras of codimension one. Remarkably, such subalgebras had already played
a prominent role in Razmyslov's work~\cite{Raz}.

For the free Lie algebra $L(X)$, the images of the values of
$\stw$ in $\gr_2 U(L(X))\simeq S^2(L(X))$ give the defining
relations of $\Sint(L(X))$, while the values of $\stLie$ span
its nilradical. It was in trying to explain this asymmetry that
we found both the short algebraic proof given here and a
geometric approach to the two identity problems. The latter,
illustrated here by Theorem~\ref{th:intersections}, will be
developed in a longer companion paper.

\section*{Acknowledgements}

The first author is grateful to Mikhail Zaicev, from whom he first
learnt of the conjecture on Lie
identities of $W_1$ while still an undergraduate,
and to Bernhard Keller and Bekzat Zhakhayev, who attended his
informal talk on 21 December 2026, in which he presented
a preliminary version of this work.
The second author thanks Vsevolod Gubarev for useful discussions.

After we had completed the first version of this paper, Paul Laubie
drew our attention to the manuscript of Hao and Chen~\cite{HC26}.
\printbibliography
\end{document}